\documentclass[11pt,a4paper]{article}
\usepackage{ifthen,latexsym,amssymb,amsmath,bbm,fixmath}
\usepackage{amssymb,amsmath,amsthm,amsfonts,latexsym}

\usepackage[nobysame,initials]{amsrefs}
\usepackage[shortlabels]{enumitem} % to use: \begin{enumerate}[(a)] \item ... \end{enumerate}
 \usepackage{xcolor}

\usepackage{graphicx}

\renewcommand{\mid}{:}
\renewcommand{\ldots}{\hspace{0.9pt}.\hspace{0.3pt}.\hspace{0.3pt}.\hspace{1.5pt}}
\renewcommand{\ge}{\geqslant}
\renewcommand{\le}{\leqslant}

\newif\ifnotesw\noteswtrue

\newcommand{\hide}[1]{}

\newcommand{\beq}[1]{\begin{equation}\label{#1}}
\newcommand{\eeq}{\end{equation}}

\newtheorem{theorem}{Theorem}
\newtheorem{lemma}[theorem]{Lemma}

\newtheorem{claim}{Claim}

\newtheorem{remark}[theorem]{Remark}

\newtheorem{proposition}[theorem]{Proposition}

\newtheorem{definition}[theorem]{Definition}

\newcommand{\comm}[1]{}

\newcommand{\Path}[4]{\ifthenelse{\equal{#1}{}}{P_{#2}(#3,#4)}{P_{#2}(#3,#4,#1)}}

\usepackage[shortlabels]{enumitem}

\newcommand{\avgdeg}{\operatorname{avgdeg}}

\usepackage[nobysame,initials]{amsrefs}

\title{Measure hyperfiniteness and lossless expansion}

\author{Jan Greb\'ik, Patrick Lutz}

\begin{document}

\maketitle

\begin{abstract}
We answer a question of Conley and Miller by constructing a successor of $\mathbb{E}_0$ for measure reducibility, i.e.\ a countable Borel equivalence relation $E$ such that $\mathbb{E}_0 <_m E$ and for any countable Borel equivalence relation $F$ such that $F \leq_m E$, either $F \equiv_M E$ or $F \leq_m \mathbb{E}_0$. In particular, $E$ is not measure hyperfinite but any countable Borel equivalence which is strictly below $E$ for measure reducibility is measure hyperfinite. We prove this in two steps. First, we reduce the existence of such an $E$ to the existence of a group action whose Schreier graph has a certain expansion property which we call ``lossless expansion'' and second we prove that such an action is given by taking a sequence of random lifts of a finite graph. The second step was proved by AI, specifically GPT Astra 6.2.
\end{abstract}

% The study of Borel reducibility, CBERs, hyperfiniteness, $\mathbb{E}_0$ etc...

% Measure reducibility, measure hyperfiniteness, successors, paper of Conley--Miller etc...

The goal of this paper is to answer a question posed by Conley and Miller~\cite{CM} about the structure of countable Borel equivalence relations (henceforth abbreviated CBERs) under measure reducibility, a reducibility notion somewhat weaker than Borel reducibility (see Section~\ref{sec:Basics} for the definition of measure reducibility and related terms). 

It is well-known that there are several major questions about hyperfinite CBERs which are in the Borel context but which are resolved in the measure context. For example, it is known that a countable increasing union of measure hyperfinite CBERs is itself measure hyperfinite but it is open whether a countable increasing union of hyperfinite CBERs is hyperfinite. Conley and Miller were motivated by the question of whether a similar situation holds for certain open questions about Borel reducibility. 

One such question they considered is the question of whether there is a dichotomy theorem for non-hyperfinite CBERs analogous to the Glimm-Effros dichotomy theorem for non-smooth CBERs~\cite{HKL}. In particular, is there a non-hyperfinite CBER $E$ such that every CBER $F$ is either hyperfinite or $E \leq_B F$? They showed that in the context of measure hyperfiniteness and measure reducibility, there is no such dichotomy theorem. In particular, they showed that if a CBER $E$ is not measure hyperfinite then there is a CBER $F$ such that $F$ is not measure hyperfinite and $E \nleq_m F$.

A second question they considered is whether there is a successor to $\mathbb{E}_0$. In other words, is there a CBER $E$ such that $\mathbb{E}_0 <_B E$ and there is no $F$ such that $\mathbb{E}_0 <_B F$ and $F <_B E$. Note that since $\mathbb{E}_0$ is universal for hyperfinite CBERs, this is equivalent to asking whether there is a minimal non-hyperfinite CBER (and the dichotomy question is equivalent to asking if there is a least non-hyperfinite CBER). They left this question open even in the context of measure reducibility. We answer it here in the affirmitive: there is a successor to $\mathbb{E}_0$ for measure reducibility.

\begin{theorem}\label{thm:Main}
    There is a successor of $\mathbb{E}_0$ under measure reducibility. More precisely, there is a CBER $E$ on a standard Borel space $X$ that is not measure hyperfinite with the property that if $F\le_m E$ for some CBER $F$ on a standard Borel space $Y$, then either $F$ is measure hyperfinite or $E\le_m F$.
\end{theorem}

The proof of Theorem~\ref{thm:Main} consists of two independent steps. First, we derive a sufficient condition for an orbit equivalence relation of a free group action to be a disjoint union of finitely many successors of $\mathbb{E}_0$. This condition relies on a notion of graph expansion which we define below and which is related to the notion of lossless expansion from theoretical computer science~\cite{TCSExpanders}. Second, we construct a specific action satisfying this property using a sequence of large random lifts of finite graphs. This second step was carried out by AI; see the AI disclosure below.

The following theorem summarizes the sufficient condition mentioned above.

\begin{theorem}\label{thm:MainDynamicalLE}
    Let $d\ge 2$ and $\mathbb{F}_d\curvearrowright (X,m,\lambda)$ be an action of the free group on $d$ generators $\mathbb{F}_d=\langle\alpha_1,\dots,\alpha_d\rangle$ on a compact metric space $(X,m)$ endowed with a Borel probability measure $\lambda$ that enjoys the following properties:
    \begin{enumerate}
        \item [\emph{I.}] \emph{({\bf full support})} $\text{supp}(\lambda)=X$, that is, every non-empty open subset of $X$ has positive measure.
        \item [\emph{II.}] \emph{({\bf measure preserving})} $\lambda(\gamma\cdot A)=\lambda(A)$ for every Borel set $A\subseteq X$ and $\gamma\in \mathbb{F}_d$.
        \item [\emph{III.}] \emph{({\bf essential freenes})} $\lambda\left(\{x\in X:\exists \gamma\in \mathbb{F}_d\setminus\{1_{\mathbb{F}_d}\} \ \gamma\cdot x=x\}\right)=0$.
        \item [\emph{IV.}] \emph{({\bf isometry})} $m(x,y)=m(\gamma\cdot x,\gamma\cdot y)$ for every $x,y\in X$ and $\gamma\in \mathbb{F}_d$.
        \item [\emph{V.}] \emph{({\bf dynamical $\lambda$-lossless expansion})} for every $\epsilon>0$ there is $\delta>0$ such that
        $$\sum_{i=1}^d\lambda\left(A\cap \alpha_i\cdot A\right)\le(1+\epsilon)\lambda(A)$$
        whenever $A\subseteq X$ is a Borel set that satisfies $\lambda(A)\le\delta$.
    \end{enumerate}
    Then the orbit equivalence relation
    $$E^{\mathbb{F}_d}_X=\left\{(x,\gamma\cdot x):x\in X, \ \gamma\in \mathbb{F}_d\right\}$$
    is a disjoint union of finitely many direct successors of $\mathbb{E}_0$ under measure reducibility.
\end{theorem}

We refer to any action that satisfies condition (V) of Theorem~\ref{thm:MainDynamicalLE} as a {\bf \emph{$\lambda$-lossless expander}}, or simply a {\bf \emph{lossless expander}} if $\lambda$ is clear from the context.

We construct an action that satisfies conditions (I)--(V) of Theorem~\ref{thm:MainDynamicalLE}.
The main difficulty stems from the tension between conditions (IV) and (V).
Indeed, condition (IV) imposes considerable structure on the action, whereas condition (V) expresses a strong small-set expansion property typical for random graphs.
For instance, it follows from \cite[Theorem 4.16(1)]{HLW2006} together with the theory of graph limits developed in \cite{HLS}, that the Bernoulli shift $\mathbb{F}_d\curvearrowright \left([0,1]^{\mathbb{F}_d},\lambda^{\otimes \mathbb{F}_d}\right)$ satisfies conditions (I)–(III) and (V), but fails to satisfy (IV) with respect to any metric compatible with the product topology.
See e.g. the proof of \cite[Theorem 1.2(a)]{CMP}.
For a related generalization to exact groups in terms of approximate hyperfiniteness of sparse factors of IID, see \cite[Theorem 1.9]{Fraczyk}.

We construct the action as an inverse limit of random towers of finite actions.
Informally, if $\mathbb{F}_d\curvearrowright (V,\mu_V)$ is an action defined on a finite set $V$ endowed with the uniform distribution $\mu_V$ and an integer $k\ge 2$, we consider an extension of this action that is a random $k$-cover of $V$.
That is, we replace each element $v\in V$ with its $k$-copies $\{v\}\times [k]$, and if $\alpha_i\cdot v=w$ we pick uniformly and independently at random a bijection between $\{v\}\times [k]$ and $\{w\}\times [k]$.
This is formalized in Section~\ref{sec:Basics}.

\begin{theorem}\label{thm:MainActions}
    Let $d\ge 2$ be an integer.
    Then there is a sequence $(k_n)_{n\in \mathbb{N}}$, with $k\ge 2$, such that almost surely the inverse limit of a sequence of finite actions $\{\mathbb{F}_d\curvearrowright (V_n,\mu_{V_n})\}_{n\in \mathbb{N}}$, where the Schreier graph of $\mathbb{F}_d\curvearrowright (V_0,\mu_{V_0})$ is the complete graph on $2d+1$ many vertices and $\mathbb{F}_d\curvearrowright (V_{n+1},\mu_{V_{n+1}})$ is an independent random $k_n$-cover of $V_n$ for every $n\in \mathbb{N}$, satisfies condition (I)--(V) of Theorem~\ref{thm:MainDynamicalLE}. 
\end{theorem}

Theorem~\ref{thm:Main} follows immediately from Theorems~\ref{thm:MainDynamicalLE} and \ref{thm:MainActions} by taking any one of the finitely many summands provided by Theorem~\ref{thm:MainDynamicalLE}.

We note that conditions (I), (II) and (IV) hold automatically in the setup of Theorem~\ref{thm:MainActions}.
The main difficulty is to establish condition (V), which in turn allows us to deduce condition (III).
We formulate the proof in the language of graph theory, where it connects with several notions of expansion previously studied in the literature.
In particular, as it turned out, the main tool in deriving (V) is the vertex--edge entropy inequality for lifts developed by Backhausz–Gerencser–Harangi \cite{BGH}.

The paper is structured as follows.
In Section~\ref{sec:Basics}, we introduce the basic notions, formulate the lossless expansion condition for sequences of graphs, and derive Theorem~\ref{thm:MainActions} from Theorem~\ref{thm:MainLosslessExp}.
In Section~\ref{sec:LEimpliesS}, we prove Theorem~\ref{thm:MainDynamicalLE}.
In Section~\ref{sec:LosslessExp}, we prove Theorem 8, which establishes lossless expansion for suitably chosen towers of random lifts. Appendix A contains the proof of the entropy inequality used in Section~\ref{sec:LosslessExp}.

\subsection*{AI Disclosure}
The work in Sections~\ref{sec:Basics} and~\ref{sec:LEimpliesS} was carried out entirely by the human authors several years ago and did not involve any use of AI. At this time the authors conjectured that the action constructed in Section~\ref{sec:LosslessExp} satisfied the conditions of Theorem~\ref{thm:MainDynamicalLE} and spent a fair amount of time trying to prove this. Recently, the authors prompted GPT Astra 6.2 to prove this and it succeeded. The authors then spent time trying to understand and refine the proof found by Astra, resulting in the proof of Theorem~\ref{thm:MainActions} in Section~\ref{sec:LosslessExp}. However, all the key ideas in this proof were found by Astra 6.2.

\begin{remark}
    After the paper was written, several further improvements were obtained with the aid of AI:
    \begin{itemize}
        \item As communicated to us by Oleg Pikhurko (personal communication), an AI-generated proof shows that the conclusion of Theorem~\ref{thm:MainDynamicalLE} can also be attained as a limit of finite nested 2-lifts.
        \item As communicated to us by Zoltán Vidnyánszky (personal communication), an AI-generated proof shows that the inverse limits of finite actions from Theorem~\ref{thm:MainActions} are almost surely orbit inequivalent.
        In particular, there are uncountably many direct successors of $\mathbb{E}_0$ under measure reducibility.
        \item An AI-generated proof strengthens the conclusion of Theorem~\ref{thm:MainDynamicalLE} from measure reducibility to Borel reducibility using the technique developd by Naryshkin and Vaccaro \cite{NV}.
    \end{itemize}
    A detailed account of these developments will appear either in a subsequent version of this paper or in separate work.
\end{remark}

\subsection*{Acknowledgments}
We thank Ben Miller for comments which led to the inception of this work and to Andrew Marks, Oleg Pikhurko and Zoltán Vidnyánszky for useful conversations.

JG was supported by an ERC CZ grant LL2608 funded by the Czech Ministry of Education, Youth and Sports from the ERC CZ Program.

\section{Basics}\label{sec:Basics}

We recall the basic notions from the theory of Borel reducibility and the theory of random regular graphs.

\subsection{Measure reducibility}
A {\bf \emph{countable Borel equivalence relation (CBER)}} $E$ on a standard Borel space $X$ is an equivalence relation on $X$ that is Borel as a subset of $X\times X$ and that satisfies that $[x]_E$ is at most countable for every $x\in X$, where $[x]_E$ denotes the $E$-equivalence class of $x\in X$.
A set $A\subseteq X$ is called {\bf \emph{$E$-invariant}} if it is a union of $E$-equivalence classes.
The {\bf \emph{$E$-saturation}} of $A\subseteq X$, denoted as $[A]_E$, is the union of $E$-equivalence classes that have non-empty intersection with $A$.
It follows from the Lusin--Novikov uniformization theorem \cite[Theorem~18.10]{Kechris} that $[A]_E$ is Borel whenever $A\subseteq X$ is Borel.

We say that a CBER $E$ on a standard Borel space $X$ is {\bf \emph{Borel reducible}} to a CBER $F$ on a standard Borel space $Y$, in symbols $E\le_B F$, if there is a Borel map $\varphi:X\to Y$ that satisfies
$$(x,y)\in E \ \Leftrightarrow \ (\varphi(x),\varphi(y))\in F$$
for every $x,y\in X$.
We say that $E$ is {\bf \emph{hyperfinite}} if it is Borel reducible to the equivalence relation $\mathbb{E}_0$ on $2^\mathbb{N}$ that is defined as
$$\mathbb{E}_0=\{(x,y)\in 2^\mathbb{N}\times 2^\mathbb{N}:|\{i\in \mathbb{N}:x(i)\not=y(i)\}|<\infty\}.$$

Canonical examples of CBERs come from group actions.
Let $\Gamma$ be a countable group that acts in a Borel way on a standard Borel space $X$.
Then the orbit equivalence relation
$$E^\Gamma_X=\left\{(x,\gamma\cdot x):x\in X \ \text{ and } \ \gamma\in \Gamma\right\}$$
is a CBER.
By the Feldman--Moore theorem \cite[Theorem~1]{FM}, every CBER is equal to an orbit equivalence relation for some countable group $\Gamma$.
If $S\subseteq \Gamma$ is finite, then the {\bf \emph{Schreier graph of an action $\Gamma\curvearrowright X$ with respect to $S$}} is the graph with vertex set $X$ and an edge relation
$$\{\{x,s\cdot x\}:x\in X \ \text{ and } \ s\in S\}.$$
Here we disregard edge multiplicities.
In Section~\ref{sec:LEimpliesS}, we will also consider the associated Schreier multigraph, retaining multiplicities and loops.

The main tool for studying CBERs comes from measure theory.
We write $\mathcal{P}(X)$ for the space of {\bf \emph{Borel probability measures}} on $X$.
A probability measure $\mu\in \mathcal{P}(X)$ is {\bf \emph{$E$-ergodic}} if every $E$-invariant Borel set $A\subseteq X$ is either $\mu$-null or $\mu$-conull.
We say that $\mu$ is $E$-quasi-invariant if
$$\mu(A)=0\quad\Longleftrightarrow\quad\mu([A]_E)=0$$
for every Borel set $A\subseteq X$.
This is equivalent with the existence of a Borel function $\rho_{E,\mu}:E\to (0,\infty)$, that is called the Radon--Nikodym cocycle, that satisfies
\begin{enumerate}
    \item [(i)] $\rho_{E,\mu}(x,z)=\rho_{E,\mu}(x,y)\rho_{E,\mu}(y,z)$ for $\mu$-a.e. $x\in X$ and every $y,z\in [x]_E$,
    \item [(ii)] for every Borel injection $\varphi:A\to X$ such that $(x,\varphi(x))\in E$ for every $x\in A$ we have
    $$\mu(\varphi(A))=\int_{A}\rho_{E,\mu}(x,\varphi(x)) \ d\mu.$$
\end{enumerate}
The Radon--Nikodym cocycle is unique up to $\mu$-null sets.
In case that $\rho_{E,\mu}=1$, we say that $\mu$ is {\bf \emph{$E$-invariant}}.
An action $\Gamma\curvearrowright (X,\mu)$ is {\bf \emph{$\mu$-preserving}} if $\mu$ is $E^\Gamma_X$-invariant.
This is the same as saying that it satisfies condition (II) in Theorem~\ref{thm:MainDynamicalLE}.
We write $\mathcal{Q}_E$ for the set of all $E$-quasi-invariant Borel probability measures on $X$, and $\mathcal{E}\mathcal{Q}_E$ for the set of all $E$-ergodic measures in $\mathcal{Q}_E$.

We say that $E$ is {\bf \emph{$\mu$-hyperfinite}} if there exists a $\mu$-conull Borel set $C\subseteq X$ such that $E\upharpoonright C\le_B \mathbb{E}_0$.
We write $\mathcal{H}_E$ for the set of all $\mu\in \mathcal{P}(X)$ such that $E$ is $\mu$-hyperfinite.
We say that $E$ is {\bf \emph{measure hyperfinite}} if it is $\mu$-hyperfinite for every $\mu\in \mathcal{P}(X)$.
We say that a CBER $E$ on a standard Borel space $X$ is {\bf \emph{measure reducible}} to a CBER $F$ on a standard Borel space $Y$, in symbols $E\le_m F$, if for every $\mu\in \mathcal{P}(X)$ there is a Borel $\mu$-conull set $C_\mu$ and a Borel map $\varphi:C_\mu\to Y$ that satisfies
$$(x,y)\in E \ \Leftrightarrow \ (\varphi(x),\varphi(y))\in F$$
for every $x,y\in C_\mu$.

The following result of Conley and Miller is our starting point.
Recall that $\mu,\nu\in \mathcal{P}(X)$ are {\bf \emph{measure equivalent}}, in symbols $\mu\sim\nu$, if they have the same null sets.
Observe that if $\mu,\nu\in \mathcal{E}\mathcal{Q}_E$, then either $\mu\perp\nu$, or $\mu\sim \nu$.

\begin{proposition}[Conley--Miller Propositon~2.4.2 in \cite{CM}]\label{pr:ConleyMiller}
    Let $E$ be a CBER on a standard Borel space $X$ with the property that $\mathcal{E}\mathcal{Q}_E\setminus \mathcal{H}_E$ is a non-empty countable union of measure classes.
    Then $E$ is a countable disjoint union of direct successors of $\mathbb{E}_0$ under measure reducibility.

    Moreover, if $\mathcal{E}\mathcal{Q}_E\setminus \mathcal{H}_E$ consists of $k$ measure-equivalence classes, then $E$ is a disjoint union of $k$ direct successors of $\mathbb{E}_0$ under measure reducibility.
\end{proposition}

The additional assertion follows directly from the proof of \cite[Proposition 2.4.2]{CM}.

\subsection{Graphs, actions and inverse limits}

We use $[k]=\{1,\dots, k\}$ and $\mathbb{N}=\{0,1,\dots\}$.

Fix an integer $d\ge 3$.
A finite graph $H=(V,E)$, where $E\subseteq \binom{V}{2}$, does not contain parallel edges or loops, and we always assume that it has maximum degree at most $d$.
Given a non-empty subset $S$ of $V$, we denote as $H[S]=(S,E[S])$ the {\bf \emph{induced graph on $S$}}.

\begin{definition}[Lifts]
    Let $k\ge 2$ be an integer.
    A {\bf \text{$k$-lift of a graph $H_0=(V_0,E_0)$}} is a graph $H_1$ with vertex set $V_1=V_0\times [k]$ and edge set $E_1$ determined by a collection of permutations $\{\sigma_{vw}\}_{vw\in E_0}$ such that
    $$E_1=\{\{(v,i),(w,\sigma_{vw}(i))\}:vw\in E_0 \ \& \ i\in [k]\}.$$
    A {\bf \text{fiber of $v\in V_0$}} is the set $\{(v,i):i\in [k]\}$, and we use the convention that $\sigma_{vw}$ denotes the permutation from the fiber of $v$ to the fiber of $w$, that is, $\sigma_{wv}=\sigma^{-1}_{vw}$ whenever $vw\in E_0$.
    For $x\in V_1$ and $xy\in E_1$, we write $\pi(x)\in V_0$ and $\pi(xy)\in E_0$ for the corresponding projections.

    A {\bf \text{random}} $k$-lift of a graph $H_0=(V_0,E_0)$ is a random graph $H_1$ with vertex set $V_1=V_0\times [k]$ and edge set $E_1$ determined by a collection of permutations $\{\sigma_{vw}\}_{vw\in E_0}$ that are taken independently and uniformly at random for each edge $vw\in E_0$.
\end{definition}

We say that $(H_n)_{n\in \mathbb{N}}$ is a {\bf \emph{($d$-regular) tower}} if $H_0$ is the complete graph on $d+1$ vertices, and $H_{n+1}$ is a $k_n$-lift of $H_n$ for some integer $k_n\ge 2$ for every $n\in \mathbb{N}$.
For each $n<m\in \mathbb{N}$, we denote as $\pi_{n,m}:V_{m}\to V_n$ the corresponding projection.
The {\bf \emph{inverse limit of a tower $(H_n)_{n\in \mathbb{N}}$}} is a graph $\mathcal{H}=(\mathcal{V},\mathcal{E})$, where
$$\mathcal{V}=\left\{(v_n)_{n\in \mathbb{N}}\in \prod_{n\in \mathbb{N}} V_n:\forall n\in \mathbb{N} \ \ \pi_{n,n+1}(v_{n+1})=v_n\right\},$$
and 
$$\mathcal{E}=\left\{\left\{(v_n)_{n\in \mathbb{N}},(w_n)_{n\in \mathbb{N}}\right\}\in \binom{\mathcal{V}}{2}:\forall n\in \mathbb{N} \ \ \{v_n,w_n\}\in E_n\right\}.$$
We set $\pi_{n,\infty}((v_n)_{n\in \mathbb{N}})=v_n$ for every $n\in \mathbb{N}$ and $(v_n)_{n\in \mathbb{N}}\in \mathcal{V}$.

We endow $\mathcal{V}$ with the canonical metric
$$m\left((v_n)_{n\in \mathbb{N}},(w_n)_{n\in\mathbb{N}}\right)=2^{-\min\{n\in \mathbb{N}:v_n\not=w_n\}}$$
with the convention that $m(x,x)=0$ for every $x\in \mathcal{V}$, and with the probability measure $\lambda$ that is the unique Borel measure that satisfies
$$\lambda\left(x\in \mathcal{V}:\pi_{n,\infty}(x)=v\right)=\frac{1}{|V_n|}$$
for every $v\in V_n$ and $n\in \mathbb{N}$.
Since $k_n\ge 2$ for every $n\in\mathbb N$, we have $|V_n|\to\infty$, and hence $\lambda$ is atomless.

The following result summarizes some well-known basic properties of the inverse limit construction.

\begin{proposition}\label{pr:BasicGraphTower}
    Let $(H_n)_{n\in \mathbb{N}}$ be a tower and $\mathcal{H}=(\mathcal{V},\mathcal{E})$ be the inverse limit of $(H_n)_{n\in\mathbb{N}}$.
    Then
    \begin{enumerate}
        \item $(\mathcal{V},m)$ is a compact metric space,
        \item $\mathcal{E}\subseteq \mathcal{V}\times \mathcal{V}$ is closed,
        \item we have
        $$\int_{A} \deg_B(x) \ d\lambda=\int_B \deg_A(x) \ d\lambda$$
        for all Borel sets $A,B\subseteq \mathcal{V}$, where $\deg_Z(x)=|\{z\in Z:(x,z)\in \mathcal{E}\}|$.
    \end{enumerate}
\end{proposition}

\subsection{Lossless expansion}

We begin by formulating a discrete analogue of the dynamical lossless expansion condition (V) in Theorem~\ref{thm:MainDynamicalLE}.

\begin{definition}[Discrete lossless expander]
    Let $\epsilon,\delta>0$.
    We say that a graph $H=(V,E)$ is an {\bf \text{$(\epsilon,\delta)$-lossless expander}} if $|E[A]|\le (1+\epsilon)|A|$ for every $A\subseteq V$ such that $|A|\le \delta|V|$.

    A sequence of graphs $(H_n)_{n\in \mathbb{N}}$ is a {\bf \text{lossless expander}} if for every $\epsilon>0$, there exist $\delta>0$ and $n_\epsilon\in \mathbb{N}$ such that $H_n$ is a $(\epsilon,\delta)$-lossless expander for every $n\ge n_\epsilon$.
\end{definition}

It follows from \cite[Theorem~4.16(1)]{HLW2006} and the Borel--Cantelli lemma that there exists an increasing sequence of integers $(k_n)_{n\in \mathbb{N}}$ such that, if $G_n$ is sampled independently and uniformly from the $d$-regular graphs on $k_n$ vertices, then $(G_n)_{n\in \mathbb{N}}$ is almost surely a lossless expander.
Our main combinatorial result, which we prove in Section~\ref{sec:LosslessExp}, is an analogue of this statement for towers of iterated random lifts.

\begin{theorem}[Random lifts are lossless expanders]\label{thm:MainLosslessExp}
    Let $d\ge 3$ be an integer.
    There is an increasing sequence of integers $(k_n)_{n\in \mathbb{N}}$ such that a tower $(H_n)_{n\in \mathbb{N}}$, where $H_{n+1}$ is a random $k_n$-lift of $H_n$ for every $n\in \mathbb{N}$, is almost surely a lossless expander.
\end{theorem}

In the rest of this section, we show how to derive Theorem~\ref{thm:MainActions} from Theorem~\ref{thm:MainLosslessExp}.
This is done by interpreting, for even $d\ge 4$, the inverse limit of a tower as an action of $\mathbb{F}_{d/2}$ on $\mathcal{V}$, and showing that discrete lossless expansion implies dynamical lossless expansion.

Let $d'\ge 2$ be an integer, and write $d=2d'$.
Recall that $\mathbb{F}_{d'}$ is freely generated by $\{\alpha_1,\dots,\alpha_{d'}\}$.
Fix an action $\mathbb{F}_{d'}\curvearrowright V_0$ such that the Schreier graph of this action with respect to $\{\alpha_1,\dots,\alpha_{d'}\}$ is equal to $H_0$, the complete graph on $d+1$ vertices.
That is,
$$E_0=\left\{\{v,\alpha_i\cdot v\}:v\in V_0 \ \text{ and } \ 1\le i\le d'\right\}.$$

Let $(H_n)_{n\in \mathbb{N}}$ be a tower.
Define an action $\mathbb{F}_{d'}\curvearrowright V_n$ by setting, for every $1\le i\le d'$, $\alpha_i\cdot v=w$ if and only if $(v,w)\in E_n$ and $\alpha_i\cdot \pi_{0,n}(v)=\pi_{0,n}(w)$.
It follows that $H_n$ is equal to the Schreier graph of this action with respect to $\{\alpha_1,\dots,\alpha_{d'}\}$.
Observe also that $\pi_{n,m}(\gamma\cdot v)=\gamma\cdot \pi_{n,m}(v)$ for every $n<m\in \mathbb{N}$, $\gamma\in \mathbb{F}_{d'}$ and $v\in V_m$.

Finally, define an action $\mathbb{F}_{d'}\curvearrowright (\mathcal{V},m,\lambda)$ by setting $\alpha_i\cdot x=y$ if and only if $(x,y)\in \mathcal{E}$ and $\alpha_i\cdot \pi_{0,\infty}(x)=\pi_{0,\infty}(y)$ for every $1\le i\le d'$.
Note that for every $(v_n)_{n\in \mathbb{N}}\in \mathcal{V}$ and $\gamma\in \mathbb{F}_{d'}$ we have
\begin{equation}\label{eq:DefAction}
    \gamma\cdot (v_n)_{n\in \mathbb{N}}=(\gamma\cdot v_n)_{n\in \mathbb{N}}.
\end{equation}
We call this action the {\bf \emph{action inverse limit of a tower $(H_n)_{n\in \mathbb{N}}$}}.

\begin{proposition}\label{pr:BasicInverseAction}
    Let $d'\ge 2$ be an integer, and $(H_n)_{n\in \mathbb{N}}$ be a $2d'$-regular tower.
    Then the Schreier graph of the action inverse limit of $(H_n)_{n\in \mathbb{N}}$ is equal to the inverse limit $\mathcal{H}$.
    Moreover, $\mathbb{F}_{d'}\curvearrowright (\mathcal{V},m,\lambda)$ satisfies conditions (I), (II) and (IV) of Theorem~\ref{thm:MainDynamicalLE}.    
\end{proposition}
\begin{proof}
    The first claim follows directly from the definitions and so does condition (I).
    To prove condition (IV), let $\gamma\in \mathbb{F}_{d'}$ and $x,y\in \mathcal{V}$.
    The claim clearly holds when $x=y$.
    Hence, we may assume that $x\not= y$ and we pick the first index $n_0\in \mathbb{N}$ such that
    $$v=\pi_{n_0,\infty}(x)\not=\pi_{n_0,\infty}(y)=w.$$
    By \eqref{eq:DefAction}, we have that $\pi_{n,\infty}(\gamma\cdot x)=\pi_{n,\infty}(\gamma\cdot y)$ for every $n<n_0$.
    As $\mathbb{F}_{d'}\curvearrowright V_{n_0}$ is an action, we get, by another application of \eqref{eq:DefAction}, that $\pi_{n_0,\infty}(\gamma\cdot x)\not=\pi_{n_0,\infty}(\gamma\cdot y)$.
    This shows that
    $$m(x,y)=m(\gamma\cdot x,\gamma\cdot y)$$
    as desired.

    Condition (II) follows from Proposition~\ref{pr:BasicGraphTower}~(3) as explained around Definition~3.1 in \cite{HLS}.
\end{proof}

\begin{theorem}\label{thm:GraphsToActions}
    Let $d'\ge 2$ be an integer and $(H_n)_{n\in \mathbb{N}}$ be a $2d'$-regular tower that is a lossless expander.
    Then the action inverse limit $\mathbb{F}_{d'}\curvearrowright (\mathcal{V},m,\lambda)$ satisfies conditions (I)--(V) of Theorem~\ref{thm:MainDynamicalLE}.
\end{theorem}
\begin{proof}
    By Proposition~\ref{pr:BasicInverseAction}, we have that conditions (I), (II) and (IV) hold.
    We show that condition (V) holds.
    Let $\epsilon>0$.
    Choose $\delta>0$ and $n_\epsilon\in\mathbb N$ witnessing the lossless expansion of $(H_n)_{n\in\mathbb N}$ for $\epsilon$.
    Let $X\subseteq \mathcal{V}$ be such that $\lambda(X)\le \delta/2$.
    By the Lebesgue density point theorem, for every $\delta/2>\eta>0$ there is $n\ge n_\epsilon$ and $A\subseteq V_n$ such that if we set
    $$\tilde{A}=\{x\in \mathcal{V}:\pi_{n,\infty}(x)\in A\},$$
    then $\lambda(X\triangle  \tilde{A})<\eta$.
    By condition (II), we also have $\lambda(\gamma\cdot X\triangle \gamma\cdot \tilde{A})<\eta$ for every $\gamma\in \mathbb{F}_{d'}$.
    
    For every $1\le i\le d'$, we have
    \begin{equation}
        \lambda(\alpha_i\cdot X\cap X)\le \lambda(\alpha_i\cdot \tilde{A}\cap \tilde{A})+2\eta.
    \end{equation}
    By the definition of the action $\mathbb{F}_{d'}\curvearrowright V_n$ and the discrete lossless expansion as $\frac{|A|}{|V_n|}=\lambda(\tilde{A})\le \delta$, we have that
    \begin{equation*}
        \begin{split}
            \sum_{i=1}^{d'}\lambda(\alpha_i\cdot \tilde{A}\cap\tilde{A})=\sum_{i=1}^{d'}\frac{|\alpha_i\cdot A\cap A|}{|V_n|}=\frac{|E_n[A]|}{|V_n|}\le (1+\epsilon)\frac{|A|}{|V_n|}=(1+\epsilon)\lambda(\tilde{A}).
        \end{split}
    \end{equation*}
    Altogether, we get that
    $$\sum_{i=1}^{d'}\lambda(\alpha_i\cdot X\cap X)\le (1+\epsilon)\lambda(\tilde{A}) +2d'\eta\le (1+\epsilon)\lambda(X)+(1+\epsilon+2d')\eta.$$
    Sending $\eta\to 0$ implies condition (V).

    Next, we show that in our setting conditions (II) and (V) imply condition (III).
    Observe that (III) is equivalent, by Proposition~\ref{pr:BasicInverseAction}, to $\mathcal{H}$ being almost surely acyclic.
    Recall that $H_0$, and consequently $\mathcal{H}$, does not contain loops or parallel edges.
    Let $E$ be the orbit equivalence induced by the action.
    For $k\ge 3$ define the $E$-invariant Borel set
    $$D_k=\{x\in \mathcal{V}:\text{minimal length of a cycle in } \mathcal{H} \text{ in the connectivity component of } x \text{ is } k\}$$
    Suppose for a contradiction that there is $k\in \mathbb{N}$ such that $\lambda(D_k)>0$.
    By \cite[Proposition~4.6]{KST}, there is a Borel set $C_k\subseteq D_k$ such that $\lambda(C_k)>0$ and $\mathcal{E}[C_k]$ consists of a  disjoint family of $k$-cycles.
    Write $\mathcal{C}_k$ for the family of cycles spanned by $C_k$.

    Observe that each $E$-class is infinite.
    Indeed, a finite $E$-class would injectively project to $V_n$ for every large enough $n\in \mathbb{N}$, contradicting lossless expansion.
    Consequently, condition (II) implies that the set of those connectivity components of $\mathcal{H}$ that contain a single cycle from $\mathcal{C}_k$ is $\lambda$-null.
    After discarding this set, we define a Borel map $\varphi$ that assigns to every cycle $p\in \mathcal{C}_k$ a cycle $p\not=\varphi(p)\in \mathcal{C}_k$ in the same $\mathcal{H}$-connectivity component of smallest possible distance.
    Set also $\Phi(p)$ to be the set of vertices spanned by $p$, $\varphi(p)$ and any shortest path, picked in a Borel way, connecting them in $\mathcal{H}$.
    For every $\ell>0$, write $\mathcal{C}_{k,\ell}$ for the set of cycles such that the distance between $p$ and $\varphi(p)$ is exactly $\ell$.
    Note that if $p\in \mathcal{C}_{k,\ell}$, then $|\Phi(p)|=2k+\ell-1$, and $\Phi(p)$ spans at least $2k+\ell$ edges.
    Let $\ell>0$ be minimal such that
    $$\lambda\left(\bigcup_{p\in \mathcal{C}_{k,\ell}}\Phi(p)\right)>0.$$

    Let $\delta>0$.
    Another application of \cite[Proposition~4.6]{KST} produces $A_\delta\subseteq \mathcal{C}_{k,\ell}$ with the property that
    $$0<\lambda\left(\bigcup_{p\in A_\delta} \Phi(p)\right)\le \delta$$
    and that the distance between $p\not= q\in A_\delta$ is at least $5(\ell+k)$.
    Set $X_\delta=\bigcup_{p\in A_\delta} \Phi(p)$.
    It follows by condition (II) that
    $$\sum_{i=1}^{d'}\lambda(\alpha_i\cdot X_\delta\cap X_\delta)=\frac{1}{2}\int_{X_\delta} \deg_X(x) \ d\lambda\ge \left(1+\frac{1}{2k+\ell-1}\right)\lambda(X)$$
    which contradicts condition (V).    
\end{proof}

\begin{proof}[Proof of Theorem~\ref{thm:MainActions}]
    Apply Theorem~\ref{thm:MainLosslessExp} with $2d\ge 4$.
    By the construction above, random lifts of the Schreier graphs correspond to random covers of the associated actions.
    The conclusion now follows from Theorem~\ref{thm:GraphsToActions} with $d'=d$.
\end{proof}

\section{Lossless expansion implies successors}\label{sec:LEimpliesS}

Let us fix an action $\mathbb{F}_d\curvearrowright (X,m,\lambda)$ as in Theorem~\ref{thm:MainDynamicalLE}, and write $E=E^{\mathbb{F}_{d}}_X$.
It is a well-known, see \cite[Proposition 1.7.1]{CM}, that conditions (II) and (III) imply that $E$ is not $\lambda$-hyperfinite.

\begin{proposition}\label{pr:ErgodicDecomp}
    Let $\mathbb{F}_d\curvearrowright (X,m,\lambda)$ be as in Theorem~\ref{thm:MainDynamicalLE}.
    Then there is an integer $k>0$ such that $\lambda$ decomposes into finitely many $E$-ergodic $E$-invariant measures $\{\lambda_j\}_{j=1}^k$.
    Moreover, if $\mu\in \mathcal{E}\mathcal{Q}_E$, then $\mu\perp\lambda$, or $\mu\sim\lambda_j$ for some $1\le j\le k$.
\end{proposition}
\begin{proof}
    By the ergodic decomposition theorem \cite[Theorem 5.12]{kechris25}, if $\lambda$ decomposes into infinitely many $E$-ergodic and $E$-invariant measures, we find for every $\delta>0$ an $E$-invariant Borel set $A_\delta\subseteq X$ such that $0<\lambda(A_\delta)\le \delta$.
    As every $E$-invariant set $A\subseteq X$ satisfies
    $$\sum_{i=1}^d \lambda(\alpha_iA\cap A)=d\lambda(A),$$
    we get a contradiction with condition (V) of Theorem~\ref{thm:MainDynamicalLE}.
    The additional part follows directly from the definitions.
\end{proof}

In order to prove Theorem~\ref{thm:MainDynamicalLE}, it is enough, by Propositions~\ref{pr:ErgodicDecomp} and \ref{pr:ConleyMiller}, to show that $E$ is $\mu$-hyperfinite for every $\mu\in \mathcal{E}\mathcal{Q}_E$ such that $\mu\perp \lambda$.
Let us fix such $\mu\in \mathcal{E}\mathcal{Q}_E$.
Before we proceed with the proof, we fix some notation that is special for this section.

Set
$$\{g_1,\dots,g_{2d}\}=\{\alpha_1,\dots,\alpha_d,\alpha_1^{-1},\dots,\alpha^{-1}_d\}.$$
We work with a slight generalization of the notion of a Schreier graph.
In the usual definition of Schreier graph it is typically assumed that the generating set acts freely on the space. 
However, as our action is free only $\lambda$-almost surely, it is desirable to work in a setting where we do not assume that the generating set acts freely.
In particular, we need to allow the Schreier graph of the action to be a multigraph, possibly with self-loops.
More precisely, using the notation above we define $\mathcal{G}$ to be the undirected multigraph where for every $x, y \in X$, the number of edges between $x$ and $y$ is equal to the number of generators or their inverses that send $x$ to $y$---i.e.\ to $|\{i\in [2d]\mid g_i\cdot x = y\}|$.

For any set $A \subseteq X$, the {\bf \emph{set of neighbors of $A$}} is the set
$$N(A) = \{x \in X: x \in A \text{ or for some $y \in A$, $x$ and $y$ are adjacent in $\mathcal{G}$}\}.$$
Note that $A \subseteq N(A)$.
Given $x\in X$, we write
$$\deg_A(x)=|\{i \in [2d] \mid g_i\cdot x \in A\}|$$
for the {\bf \emph{degree of $x$ in $A$}}.
If $A\subseteq X$ is measurable with positive measure, then we define the {\bf \emph{average degree of $A$}} as
$$\avgdeg(A) = \frac{1}{\lambda(A)}\int_{A}\deg_A(x)\,d\lambda.$$
We work with the following more combinatorial version of dynamical lossless expansion that is easily seen to be equivalent with condition (V) of Theorem~\ref{thm:MainDynamicalLE}.

\begin{proposition}
	Let $\mathbb{F}_d\curvearrowright (X,m,\lambda)$ be an action that satisfies conditions (I)--(V) of Theorem~\ref{thm:MainDynamicalLE}.
    Then for every $\epsilon > 0$ there is some $\delta > 0$ such that for all $A \subseteq X$ with $0 < \lambda(A) \leq \delta$, the average degree of $A$ is at most $2 + \epsilon$.
\end{proposition}

The main work in proving that $E$ is $\mu$-hyperfinite goes into proving the following proposition.

\begin{proposition}\label{pr:MainLE}
For every $\epsilon > 0$, there is a Borel set $A_\epsilon$ such that $\mu(A_\epsilon) \leq \epsilon$ and $\mathcal{G}$ restricted to $X\setminus A_\epsilon$ generates a hyperfinite equivalence relation.
\end{proposition}

Using this proposition, we can finish the proof of the main theorem as follows.

\begin{proof}[Proof of Theorem~\ref{thm:MainDynamicalLE} from Proposition~\ref{pr:MainLE}]
By a result of Dye and Krieger \cite[Theorem 8.27]{kechris25}, it suffices to show that $E$ is a countable increasing union of $\mu$-hyperfinite Borel equivalence relations. By Proposition~\ref{pr:MainLE}, for each $n$ we can find a Borel set $A_n$ such that $\mu(A_n) \leq 2^{-n}$ and $\mathcal{G}$ restricted to $X\setminus A_n$ generates a hyperfinite equivalence relation. Let $B_n = X\setminus \bigcup_{m \geq n}A_m$.

The idea is essentially that we can write $E$ as a union of the equivalence relations generated by $\mathcal{G}$ restricted to each $B_n$. However, in order for this union to be literally equal to $E$, we need to modify these equivalence relations a bit.

First, let $A = \bigcap_n \bigcup_{m \geq n}A_m$ and note that $\mu(A) = 0$. Since $\mu$ is quasi-invariant, the $E$-saturation of $A$ also has $\mu$ measure $0$. Let $A'$ denote this $E$-saturation.

Now for each $n$, let $E_n$ be the equivalence relation which is equal to $E$ on $A'$ and is generated by $\mathcal{G}$ restricted to $B_n$ outside of $A'$. More precisely, for any $x, y \in X$:
\begin{itemize}
\item If $x \in A'$ or $y \in A'$ then $x E_n y$ if and only if $x E y$.
\item If $x, y \notin A'$ then $x E_n y$ if and only if either $x = y$ or there is a path in $\mathcal{G}$ between $x$ and $y$ such that each vertex on the path is in $B_n$.
\end{itemize}

Note that for each $x$ which is not in $A'$ or $B_n$, the $E_n$-equivalence class of $x$ just consists of $x$ by itself. Thus if we delete the elements of $A'$ then $E_n$ just consists of the equivalence relation on $B_n$ generated by $\mathcal{G}$ restricted to $B_n$ together with a bunch of equivalence classes of size $1$. Since $\mathcal{G}$ restricted to $B_n$ generates a hyperfinite equivalence relation (by our choice of $A_n$'s), it is easy to see that each $E_n$ becomes hyperfinite after we delete $A'$. Since $\mu(A') = 0$, this means that $E_n$ is $\mu$-hyperfinite.

It is also easy to check that for each $n$, $E_n \subseteq E_{n + 1}$. So to finish the proof, we just need to show that $E = \bigcup_n E_n$. Fix $x, y \notin A'$ such that $x E y$. We need to show that for some $n$, $x E_n y$. Since $x E y$, there is a path between $x$ and $y$ in $\mathcal{G}$, say $x = z_0, z_1, \ldots, z_k = y$. Since $x \notin A'$ and all of these $z_i$'s are in the same $E$-equivalence class as $x$, it follows from the $E$-saturation of $A'$ that none of the $z_i$'s are in $A'$ either. Thus none of them are in $A = \bigcap_n\bigcup_{m \geq n}A_m$ and since there are only finitely many of them, there must be some $n$ such that none of them are in $\bigcup_{m \geq n}A_m$. Thus all of them are in $B_n$. Hence there is a path between $x$ and $y$ in $\mathcal{G}$, all of whose vertices are in $B_n$ and so $x E_n y$, as desired.
\end{proof}

\subsection{Proof of Proposition~\ref{pr:MainLE}}
To establish hyperfiniteness in the proof of Proposition~\ref{pr:MainLE}, we will use the following fact, which follows from results of Dougherty, Jackson and Kechris \cite{DJK}.

\begin{definition}
An {\bf \emph{orientation}} of an undirected multigraph is a choice of direction for each edge so that in the resulting directed graph, each vertex $x$ has at most one neighbor $y$ with a directed edge from $x$ to $y$.
\end{definition}

\begin{remark}
In the case where the graph is simple (i.e. no multiple edges), the last part of the above definition is equivalent to saying that each vertex has outdegree at most one. The above definition differs from this by allowing some vertices to have outdegree more than one when all outgoing edges go to the same vertex.
\end{remark}

\begin{proposition}
Any equivalence relation generated by a Borel orientable Borel graph of countable degree is hyperfinite.
\end{proposition}

\begin{proof}
By results of Dougherty, Jackson and Kechris, every equivalence relation generated by a single countable-to-one Borel function is hyperfinite. Suppose $E$ is generated by a Borel orientable Borel graph $G$ of countable degree and pick a suitable orientation of $G$. Define a function $f$ as follows. If $x$ has some outgoing edge then define $f(x)$ to be the unique point $y$ which some outgoing edge points to. Otherwise, define $f(x)$ to be $x$. The assumption that $G$ has countable degree is necessary to ensure that $f$ is Borel (via the Luzin-Novikov theorem) and countable-to-one.
\end{proof}

\subsubsection{Proof outline}

We will now explain our strategy for proving the key Proposition~\ref{pr:MainLE}. Recall our goal: we are given $\epsilon > 0$ and we want to delete a set of $\mu$-measure at most $\epsilon$ so that $\mathcal{G}$ restricted to the remaining points generates a hyperfinite equivalence relation. To ensure hyperfiniteness, we will make sure that after deleting our chosen vertices, $\mathcal{G}$ has a Borel orientation.

Actually, we will delete vertices and orient the edges of $\mathcal{G}$ in parallel. In particular, we will carry out a transfinite process of countable length where on each step we delete some vertices and orient some others (by which we mean orient all remaining edges adjacent to that vertex). Along the way we will have to satisfy some requirements:
\begin{enumerate}
\item We will make sure that on each step the set of vertices that we either delete or orient has $\mu$-positive measure. This ensures that the transfinite recursion only lasts countably many steps.
\item We will make sure that on each step, the $\mu$-measure of vertices that we delete is much smaller than the $\mu$-measure of vertices we orient. This ensures that in the end, only a small amount of vertices are deleted.
\item We will make sure that we only direct an edge away from a vertex after all its other edges have been either oriented or deleted. This ensures that each vertex has outdegree at most $1$.
\item And of course, we will make sure that what we do on each step is Borel.
\end{enumerate}
The assumption that $\mathcal{G}$ is a $\lambda$-lossless expander will be used to ensure that on each step it is actually possible to orient a large amount of vertices by deleting a small amount of vertices.

We will now fix some notation and make more precise how our transfinite recursion will work. We will form a sequence of sets $\langle B_\alpha, C_\alpha, D_\alpha\rangle$ which should be thought of as follows: $B_\alpha$ denotes the set of vertices that have been oriented by stage $\alpha$, $D_\alpha$ denotes the set of vertices that have been deleted and $C_\alpha$ denotes the set of vertices which still need to be taken care of (i.e.\ which have yet been oriented or deleted). Along the way, we will also pick directions for some of the edges in $\mathcal{G}$, but we will not fix any special notation for this.

For technical reasons, we will have to ensure that the sets $C_\alpha$ are always closed and $\lambda(C_\alpha) = 0$. In order to have this on the first step, we can reason as follows: since $\mu$ and $\lambda$ are orthogonal, there is a Borel set $A$ such that $\mu(A) = 1$ and $\lambda(A) = 0$. By inner regularity of $\mu$, there is a closed set $C$ such that $\mu(C) \geq 1 - \epsilon/2$. Before beginning the transfinite recursion, we will delete all vertices not in $C$. I.e.\ we set $B_0 = \varnothing$, $C_0 = C$ and $D_0 = X\setminus C$.

During our transfinite recursion, we will ensure the following holds for each $\alpha$.
\begin{enumerate}
\item The sets $B_\alpha, C_\alpha, D_\alpha$ form a partition of $X$.
\item For every $\beta < \alpha$, $B_\beta \subseteq B_\alpha$, $C_\beta \supseteq C_\alpha$ and $D_\beta \subseteq D_\alpha$.
\item The set $C_\alpha$ is closed and the sets $B_\alpha$ and $D_\alpha$ are Borel, as is the orientation we have formed by step $\alpha$.
\item For every $x \in B_\alpha$, we have picked an orientation for all edges adjacent to $x$ whose other endpoint is in $B_\alpha \cup C_\alpha$ (i.e.\ not yet deleted).
\item We have $\mu(C_{\alpha}\setminus C_{\alpha + 1}) > 0$, i.e.\ we delete and orient a positive measure of vertices on every step.
\item We have $\mu(D_{\alpha + 1}\setminus D_\alpha) \leq (\epsilon/2)\cdot\mu(B_{\alpha + 1}\setminus B_\alpha)$, i.e.\ on each step, we orient many more vertices than we delete.
\end{enumerate}
As we have already said, we begin with $B_0 = \varnothing, C_0 = C$ and $D_0 = X\setminus C$. On limit steps, we will do the obvious thing. Each successor step will consist of two phases: first, we will iteratively orient and remove from consideration vertices of degree one (which we can essentially do ``for free,'' without deleting any vertices) and second, we will try to find long paths, delete one vertex from each such path and orient the rest. The second phase is more complicated and constitutes the bulk of the proof. Here by ``long path'' we mean a path where every vertex along the path except for the endpoints has degree exactly two. The key idea is that by removing one vertex from such a path we can orient all the remaining vertices on the path and if the path is long enough then the weight of the vertex we remove is much smaller than the combined weight of the vertices we orient.

\subsection{Phase one: Removing vertices of degree one}

Suppose we are on step $\alpha$ and have already formed sets $B_\alpha, C_\alpha, D_\alpha$ satisfying the conditions listed above. We wil begin step $\alpha + 1$ by forming sets $B_\alpha', C_\alpha'$ by iteratively orienting and removing vertices of degree at most one.

More precisely, we will form a sequence of sets $\langle B_\alpha^n, C_\alpha^n\rangle_{n \in \mathbb{N}}$ as follows. We start with $B_\alpha^0 = B_\alpha$ and $C_\alpha^0 = C_\alpha$. Then given $B_\alpha^n, C_\alpha^n$, we remove all vertices in $C_\alpha^n$ which have at most one neighbor in $C_\alpha^n$ and add them to $B_\alpha^{n + 1}$. More specifically, we remove from $C_\alpha^n$ the set of vertices
\[
  \{x \in C_\alpha^n \mid \exists^{\leq 1}i \in [2d],\, g_i\cdot x \in C_\alpha^n\}.
\]
For each such vertex $x$, we point its remaining edge away from it, unless its unique neighbor also has degree one (in which case we pick an arbitrary orientation for the edge). We then set $B_\alpha' = \bigcup_n B_\alpha^n$ and $C_\alpha' = \bigcap C_\alpha^n$.
% \[
%   \text{add a picture}
% \]

\begin{claim}
The set $C_\alpha'$ is closed.
\end{claim}

\begin{proof}
By induction, it is enough to check that on each step, we remove from $C_\alpha^n$ a set which is open in the relative topology of $C_\alpha^n$, under the assumption that $C_\alpha^n$ itself is closed. This can be seen by writing the set as follows:
\begin{align*}
  \{x \in C_\alpha^n \mid \exists^{\leq 1}i \in [2d],\, g_i\cdot x \in C_\alpha^n\} &= C_\alpha^n\cap \bigcup_{i \in [2d]}\bigcap_{j \neq i}\{x \mid g_j\cdot x \notin C_\alpha^n\}\\
&= C_\alpha^n\cap \bigcup_{i \in [2d]}\bigcap_{j \neq i}X\setminus g_j^{-1}(C_\alpha^n).
\end{align*}
Since each $g_j$ is an isometry and $C_\alpha^n$ is closed by assumption, $X\setminus g_j^{-1}(C_\alpha^n)$ is open, which is enough to finish the proof.
\end{proof}

\begin{claim}
Every vertex in $C_\alpha'$ has degree at least two.
\end{claim}

\begin{proof}
Recall that we defined the degree of a vertex $x \in C_\alpha'$ as
\[
  \deg_{C_\alpha'}(x) = |\{i \in [2d] \mid g_i\cdot x \in C_\alpha'\}|.
\]
Suppose for contradiction that some $x \in C_\alpha'$ has $\deg_{C_\alpha'}(x) < 2$. WLOG we may assume that for all $i \neq 1$, $g_i\cdot x \notin C_\alpha'$. So for each $i \neq 1$, there is some $n_i \in \mathbb{N}$ such that $g_i\cdot x \notin C_\alpha^{n_i}$. But then $x$ has degree at most $1$ in $C_\alpha^N$ where $N = \max_{i \neq 1}n_i$ and so $x$ should have been removed at that stage.
\end{proof}

\subsubsection{Phase two: Cutting long paths}

The key point of phase one was to obtain a set where every vertex has degree at least two, which will enable some technical arguments in this second phase.

The first step of this phase is to check if $\mu(C_\alpha') = 0$. If so, we can simply delete all remaining vertices and then stop. In other words, set $B_{\alpha + 1} = B_\alpha', C_{\alpha + 1} = \varnothing,$ and $D_{\alpha + 1} = D_\alpha \cup C_\alpha'$ and end the recursion at step $\alpha + 1$. So for the rest of this section, we may assume $\mu(C_\alpha') > 0$.

The basic idea of this phase is that we will look for long paths where all vertices in the path have degree exactly $2$. If we find such a path, we can delete the ``lowest weight vertex'' on the path and then orient all the others. We will now make all this more precise, including the notion of the ``lowest weight vertex'' on a path.

To make this last notion precise, let $\rho\colon G \times X \to \mathbb{R}_{> 0}$ be a Radon-Nikodym cocycle for the action of $G$ on $X$ with respect to $\mu$. In other words, for each $g \in G$ and Borel set $A \subseteq X$,
\[
  \mu(g\cdot A) = \int_A\rho(g, x)\, d\mu
\]
and $\rho$ satisfies the usual cocycle identity. Now suppose $F \subseteq X$ is a finite, connected set of vertices. By the ``lowest weight vertex'' in $F$ we mean the following. Pick some ``reference vertex'' $y \in F$ and for each $x \in F$, let $g_x$ be such that $g_x\cdot y = x$. Then the lowest weight vertex in $F$ denotes the vertex $x$ which minimizes $\rho(g_x, y)$. Note that by the usual cocycle identity, this is independent of the choices of $y$ and $\langle g_x\rangle_{x \in F}$. Also note that in some cases there might be multiple ``lowest weight vertices'' if there are multiple vertices $x$ minimizing $\rho(g_x, y)$. 

Next, we will give a precise definition of the kind of path we want to consider (which is mostly straightforward, but there are a few subtleties).

\begin{definition}
A {\bf \emph{simple path}} in $C_\alpha'$ is a sequence $x_1, \ldots, x_n$ of vertices in $C_\alpha'$, each of which has degree exactly $2$ in $C_\alpha'$, for which there exists a sequence $i_1,\ldots,i_{n - 1} \in [2d]$ such that
\begin{itemize}
\item For each $1\leq l < n$, $g_{i_l}\cdot x_{l} = x_{l + 1}$.
\item For each $1 < l < n$, $g_{i_l} \neq g_{i_{l - 1}}^{-1}$.
\end{itemize}
We will refer to $n$ as the {\bf \emph{length}} of the path.
\end{definition}

Essentially a simple path is a path in which every vertex has degree exactly two and if we take a step along some edge, we don't immediately traverse the same edge in the opposite direction. Note that simple paths are allowed to repeat vertices so an isolated cycle of any length can be used to form an arbitrarily long simple path just by going around and around the cycle many times. In particular, if $x \in C_\alpha'$ is a fixed point of some $g_i$ then we can form an arbitrarily long simple path which consists of $x$ repeated many times in a row.

For each $L > 0$, let $A_L$ denote the set of vertices which lie on some simple path of length $L$. Next, fix some $L \geq 2/\epsilon + 1$. We will remove from $C_\alpha'$ every vertex in $A_L$.

% Note that the set of such vertices looks as follows:
% \[
%   \text{picture of $A_L$}
% \]

Note that the set $A_L$ consists of exactly the following:
\begin{enumerate}
    \item Finite cycles where each vertex in the cycle is only connected by to its neighbors in the cycle. Note that this includes cycles of size $1$ (i.e. vertices which are fixed points of some $g_i$).
    \item Infinite lines.
    \item Infinite rays beginning with a vertex of degree higher than $2$ (though note that the beginning vertex itself will not be part of $A_L$ because it does not have degree $2$).
    \item Finite paths of length at least $L$ beginning and ending with vertices of degree higher than $2$ (and note that, again, the endpoints themselves will not be part of $A_L$).
\end{enumerate}
We can handle each of these cases as follows.
\begin{enumerate}
\item For the cycles, we can pick an arbitrary orientation (in a Borel way) and not delete anything.
\item For the rays, we can orient them towards the starting point and not delete anything.
\item For the finite paths, we can pick the vertex of lowest weight on the path (excluding the endpoints and breaking ties arbitrarily), delete it and orient the remaining vertices on the path away from the deleted one.
\item For the infinite lines, we can (in a Borel way) first choose a maximal set of vertices on the path which are all distance at least $L + 2$ apart (in the graph metric). This partitions the line into infinitely many finite segments. We can then delete the lowest weight vertex from each segment (breaking ties arbitrarily). This leaves us with a disjoint union of finite segments. Within each of these segments, we can pick one endpoint and orient all vertices in the segment toward that endpoint.
\end{enumerate}
We can now define $B_{\alpha + 1}$ to be $B_\alpha'$ together with the vertices oriented by the procedure above, $D_{\alpha + 1}$ to be $D_\alpha$ together with the vertices deleted by the procedure above and $C_{\alpha + 1}$ to be everything left over---i.e.\ $C_\alpha' \setminus A_L$.

We now need to check that we have maintained all the conditions we promised about the transfinite recursion. There are only three that are not obvious:
\begin{enumerate}
\item We need to check that $C_{\alpha + 1}$ is still closed.
\item We need to check that we have actually handled a set of vertices of positive $\mu$-measure.
\item We need to check that we have oriented many more vertices than we have deleted.
\end{enumerate}
The first and third of these are relatively straightforward; the bulk of the proof is in proving the second (and this is where we will use $\lambda$-lossless expansion, the fact that $G$ acts by isometries, the fact that $\mu$ is orthogonal to $\lambda$ and the fact that $C_\alpha'$ is closed). We will prove all of them in the next subsection.

\subsubsection{Proving the claims}

\begin{claim}
The set $C_{\alpha + 1}$ is closed.
\end{claim}

\begin{proof}
Since $C_{\alpha + 1} = C_\alpha' \setminus A_L$, it is enough to check that the set $A_L$ is open in the relative topology on $C_\alpha'$.

First, for every $i, j$, let $B_{ij}$ denote the following set
\[
B_{ij} = \{x \in C_\alpha' \mid \forall l \neq i, j,\, g_l\cdot x \notin C_\alpha'\}.
\]
Note that since every element of $C_\alpha'$ has degree at least $2$, if $x \in B_{ij}$ then it must be the case that $i \neq j$ and $g_i\cdot x$ and $g_j\cdot x$ are both in $C_\alpha'$---i.e.\ that $x$ has degree exactly $2$. Furthermore, it is clear that $B_{ij}$ is open in $C_\alpha'$.

For each $k \leq L$, let $A^k_L$ denote the set of points which are the $k^\text{th}$ point in some simple path of length $L$ and note that $A_L = \bigcup_{k \leq L}A^k_L$. Thus it suffices to show each $A^k_L$ is open in $C_\alpha'$.

We will just show that $A^1_L$ is open since the other cases are similar but require more notation. We claim that $A^1_L$ can be written as follows.
\begin{align*}
  A^1_L = \{x \in C_\alpha' \mid \exists i_1,\ldots,i_L, j_1,\ldots,j_L \in [2d]\,(&x \in B_{i_1, j_1} \text{ and } \ldots \text{ and } g_{i_{L - 1}}\cdots g_{i_1} \cdot x \in B_{i_L, j_L}\\
  & \text{and }g_{i_2} \neq g_{i_1}^{-1} \text{ and } \ldots \text{ and } g_{i_{L- 1}} \neq g_{i_{L - 2}}^{-1})\}.
\end{align*}
The point is that since $x \in B_{i_1j_1}$, $x$ has degree $2$ and $g_{i_1}\cdot x$ is in $C_\alpha'$ and so on. Note that when written in this form, it is clear that $A^1_L$ is open in $C_\alpha'$.
\end{proof}

\begin{claim}
The $\mu$-measure of the set of vertices which were oriented in this phase is at least $2/\epsilon$ times the $\mu$-measure of the set of vertices which were deleted.
\end{claim}

\begin{proof}
The point is that we only deleted vertices when they were the lowest weight vertex on a long path, all of whose other vertices we oriented.

More precisely, note that each vertex we deleted lay on a finite path of length at least $L$ for which we were able to orient all the other vertices. Moreover, we can associate a unique such path to each deleted vertex in such a way that all of these paths are disjoint. By trimming vertices from each such path, we may assume they all have length exactly $L$.

We will now fix some notation. Let $B$ denote the set of vertices which were oriented on this phase and $D$ the set of vertices which were deleted. For $x \in D$, let $F_x$ denote the set of vertices other than $x$ in the unique path associated to $x$. Note that each element of $F_x$ is in $B$. For each $y \in F_x$, let $g_y$ be an element of $G$ which sends $x$ to $y$ and let $S_x = \{g_y \mid y \in F_x\}$.

Using this notation, we have that
\[
  B \supseteq \bigcup_S\bigcup_{g \in S}g\cdot\{x \in D \mid S_x = S\}.
\]
Note that for each $x \in D$ and $y \in F_x$, by our choice of deleted vertices we have $\rho(g_y, x) \geq 1$. Thus we can calculate
\begin{align*}
\mu(B) &\geq \sum_S \sum_{g \in S}\int_{\{x \in D \mid S_x = S\}}\rho(g, x)\,d\mu\\
       &\geq \sum_S\sum_{g \in S}\int_{\{x \in D \mid S_x = S\}}1\, d\mu\\
       &= \sum_S\sum_{g \in S}\mu(\{x \in D \mid S_x = S\})\\
       &= \sum_S(L - 1)\mu(\{x \in D \mid S_x = S\})\\
       &\geq (L - 1)\sum_S\mu(\{x \in D \mid S_x = S\})\\
       &= (L - 1)\mu(D).
\end{align*}
Since $L - 1 \geq 2/\epsilon$, this is enough to finish the proof.
\end{proof}

\begin{claim}
For every $L > 0$, $\mu(A_L) > 0$. Note that $A_L \subseteq C_{\alpha}\setminus C_{\alpha + 1}$, so this ensures that $\mu(C_{\alpha}\setminus C_{\alpha + 1}) > 0$.
\end{claim}

\begin{proof}
Suppose for contradiction that $\mu(A_L) = 0$. Because $\mu$ is quasi-invariant, the $E$-saturation of $A_L$ must also have measure $0$. Since $\mu(C_\alpha') > 0$, this implies there must be some connected component of $C_\alpha'$, none of whose vertices lie on a simple path of length $L$. The idea is that this connected component violates the lossless expansion property of $\mathcal{G}$. However, this connected component is countable and thus (likely) has $\lambda$-measure $0$. So in order to apply the lossless expansion condition, we will first have to upgrade the set to one of positive (but very small) $\lambda$-measure. To that end, let $Y$ be the closure of this set in $X$.

First we claim that every vertex in $Y$ has degree at least two. Note that if $x \in Y$ then it is the limit of a sequence of points $x_1, x_2, \ldots$ in the connected component, each of which has degree at least $2$. Thus there are sequences of generators $g_1, g_2, \ldots$ and $h_1, h_2,\ldots$ such that for each $n$, $g_n\cdot x_n$ and $h_n\cdot x_n$ are both in the connected component. Since there are only finitely many generators, there must be some sequence $n_0, n_1, \ldots$ along which $g_n$ and $h_n$ are both constant, with values $g$ and $h$, respectively. Since $g$ and $h$ are isometries we get that $g\cdot x$ and $h\cdot x$ are both in $Y$. In other words, $x$ has degree at least $2$ in $Y$.

Next, we claim that there are no simple paths in $Y$ of length $L$. Let $x_1,\ldots, x_L$ along with $g_{i_1},\ldots,g_{i_{L - 1}}$ be such a path. Let $y_1, y_2, \ldots$ be a sequence in the connected component which converges to $x_1$. We will argue by induction on $j \leq L$ that for all $n$ large enough, $g_{i_j}\cdots g_{i_1}\cdot y_n$ is in the connected component. Let us just explain why $g_{i_1}\cdot y_n$ is eventually in the connected component---the rest of the proof is similar. If not, then since each $y_n$ has degree at least $2$, for infinitely many $n$, we can find generators $h_n$ and $h_n'$ such that $h_n\cdot y_n$ and $h_n'\cdot y_n$ are both in the connected component. As in our argument above, we can find a subsequence on which $h_n$ and $h_n'$ are constant, with values $h$ and $h'$. Thus $h\cdot x_1, h'\cdot x_1$ and $g_{i_1}\cdot x_1$ are all in $Y$, contradicting the assumption that $x_1$ has degree $2$ in $Y$ (implicit in the assumption that it is on a simple path). Having proved this claim, for all large enough $n$ we have that all of $y_n,\ldots, g_{i_{L - 1}}\cdots g_{i_1}y_n$ are all in the connected component. By repeating the same style of arguments, we can show that for all large enough $n$, all of these points have degree exactly $2$ in the connected component and thus form a simple path of length $L$, which is a contradiction.

Note that since $C_\alpha'$ is closed and $Y$ is the closure of a subset of $C_\alpha'$, $Y \subseteq C_\alpha'$. Thus $\lambda(Y) = 0$. We will now try to turn $Y$ into a set with positive (but very small) $\lambda$-measure which has similar graph-theoretic properties. To do so, for every $\eta > 0$, define the {\bf \emph{$\eta$-thickening}} of $Y$ to be the set
\[
  Y_\eta = \{x \in X \mid x \text{ is within distance $\eta$ of some element of $Y$ (in the metric on $X$)}\}.
\]
Since $Y$ is closed, $Y = \bigcap_{\eta > 0} Y_\eta$. At the same time, since $\lambda$ is proper, each $Y_\eta$ has positive $\lambda$-measure. This implies that we can find $\eta$ such that $Y_\eta$ has arbitrarily small but positive $\lambda$-measure. However, we will show that $Y_\eta$ has average degree bounded above $2$, violating the fact that $\mathcal{G}$ is a $\lambda$-lossless expander.

To see why $Y_\eta$ has average degree bounded above $2$, let's make some observations about $Y_\eta$. First, every vertex in $Y_\eta$ has degree at least $2$. For suppose $x \in Y_\eta$ then $x$ is within distance $\eta$ of some element $x'$ of $Y$. Since $x' \in Y$, it has degree at least 2 in $Y$. In other words, there are $i_1, i_2 \in [2d]$ such that $g_{i_1}\cdot x'$ and $g_{i_2}\cdot x'$ are both in $Y$. Since $g_{i_1}$ and $g_{i_2}$ are both isometries of $X$, $g_{i_1}\cdot x$ and $g_{i_2}\cdot x$ are within distance $\eta$ of $g_{i_1}\cdot x'$ and $g_{i_2}\cdot x'$, respecitvely, and hence in $Y_\eta$. For similar reasons, every vertex in $Y_\eta$ is within distance $L$ (in the graph metric) of some vertex of degree larger than $2$ (that the same holds for $Y$ follows from the fact that there are no simple paths of length $L$ and that every vertex has degree at least $2$). Let $Z$ denote the set of vertices in $Y_\eta$ of degree greater than $2$. Thus we have
\[
  Y_\eta \subseteq Z\cup \bigcup_{l \leq L}\bigcup_{i_1,\ldots,i_l \in [2d]}g_{i_1}\cdots g_{i_l}Z.
\]
Since $\lambda$ is $G$-invariant, this implies that
\[
  \lambda(Y_\eta) \leq \lambda(Z) + \sum_{l \leq L}\sum_{i_1,\ldots, i_l \in [2d]}\lambda(Z) \leq (L(2d)^L + 1)\lambda(Z)
\]
Since every vertex in $Y_\eta$ has degree at least $2$, and all vertices in $Z$ have degree at least $3$, the average degree of $Y_\eta$ is at least
\[
  \frac{2\lambda(Y_\eta) + \lambda(Z)}{\lambda(Y_\eta)} = 2 + \frac{\lambda(Z)}{\lambda(Y_\eta)} \geq 2 + \frac{\lambda(Z)}{(L(2d)^L + 1)\lambda(Z)} = 2 + \frac{1}{L(2d)^L + 1}
\]
which is bounded above $2$.
\end{proof}

\subsubsection{Verification}

We can now finish the proof of Proposition~\ref{pr:MainLE}. Let $B = \bigcup_\alpha B_\alpha$ and $D = \bigcup_\alpha D_\alpha$. We claim that $B$ is a Borel set, $\mu(B) \geq 1 - \epsilon$ and $\mathcal{G}$ restricted to $B$ generates a hyperfinite equivalence relation.

First note that since $\mu(C_\alpha)$ decreases by a positive amount on every step, the recursion must stop after countably many steps. Thus $B = \bigcup_\alpha B_\alpha$ is a countable union of Borel sets, hence Borel itself.

Next, note that when the recursion stops, $C_\alpha$ is empty and thus $X = B \cup D$. So to prove that $\mu(B) \geq 1 - \epsilon$, it is enough to prove $\mu(D) \leq \epsilon$. To see this, simply note that we ensured that $\mu(D_0) \leq \epsilon/2$ and for each $\alpha$, $\mu(D_{\alpha + 1}\setminus D_\alpha) \leq (\epsilon/2)\mu(B_{\alpha + 1}\setminus B_\alpha)$, so we have
\begin{align*}
\mu(D) = \mu(D_0 \cup \bigcup_{\alpha}D_{\alpha + 1}\setminus D_\alpha) &= \mu(D_0) + \sum_{\alpha}\mu(D_{\alpha + 1}\setminus D_\alpha)\\
&\leq \epsilon/2 + (\epsilon/2)\sum_{\alpha}\mu(B_{\alpha + 1}\setminus B_\alpha)\\
&= \epsilon/2 + (\epsilon/2)\mu(\bigcup_{\alpha}B_{\alpha + 1}\setminus B_\alpha) = \epsilon/2 + (\epsilon/2)\mu(B) \leq \epsilon.
\end{align*}

Finally, note that each time we added a vertex to some $B_\alpha$, it was because we had oriented all its edges and that we never oriented an edge an edge away from a vertex unless we had already oriented (or deleted) all the other edges adjacent to that vertex, either on a previous stage or the same stage. Thus $\mathcal{G}$ restricted to $B$ has a Borel orientation and so is hyperfinite.

\section{Towers are losless expanders}\label{sec:LosslessExp}

Fix an integer $d\ge 2$.
Our aim in this section is to prove Theorem~\ref{thm:MainLosslessExp} that we recall here for convenience.

\begin{theorem}[Random lifts are lossless expanders]
    There is an increasing sequence of integers $(k_n)_{n\in \mathbb{N}}$ such that $(H_n)_{n\in \mathbb{N}}$ is almost surely a lossless expander, where $H_0$ is the complete graph on $(d+1)$-vertices and $H_{n+1}$ is a random $k_n$-lift of $H_n$ for every $n\in \mathbb{N}$.
\end{theorem}

The proof has two main steps.
First, we isolate a deterministic condition for a lift, that we call a {\bf \emph{good lift}}, that holds asymptotically almost surely for a random $k$-lift of any base graph $H_0$ as $k\to \infty$.
Second, we show that in a sequence of good lifts, we can control the evolution of any set $A$ that spans at least $\rho|A|$ edges, where $\rho>1$, using the energy of projections of $A$ to previous levels.

In what follows, all logarithms are natural and we use the convention that $0\log(0)=0\log(\infty)=0\log(0/0)=0$, and $0\cdot h(0/0)=0$, where $h$ is the binary entropy function.

\subsection{Distributions on graphs}

Let $H=(V,E)$ be a graph.
A {\bf \emph{distribution on $V$}} is a function $m:V\to [0,1]$ such that $\sum_{v\in V} m(v)=1$.
We set $m(S)=\sum_{v\in S}m(v)$ for every $S\subseteq V$.
A {\bf \emph{relative entropy of a distribution $m$ with respect to the uniform distribution}} is given by the formula
$$D_H(m)=\sum_{v\in V} m(v)\log(|V|m(v)).$$

\begin{claim}\label{cl:BasicEntropySize}
    Let $H=(V,E)$ be a graph and $m$ be a distribution on $V$.
    Then $D_H(m)\ge 0$ with equality if and only if $m=\frac{1}{|V|}$.
    Moreover, if $S\subseteq V$ is non-empty, then
    $$\frac{|S|}{|V|}= \exp(-D_H(m_S)),$$
    where $m_S$ is the uniform distribution on $S$.
\end{claim}
\begin{proof}
    The first claim follows from the well-known fact that relative entropy is always non-negative.
    For the additional part, we write
    $$D_H(m_S)=\sum_{v\in V} m_S(v)\log(|V|m_S(v))=\log\left(\frac{|V|}{|S|}\right),$$
    which implies the claim.
\end{proof}

\begin{definition}
    We say that a distribution $m$ on $V$ is {\bf \text{$\rho$-admissible}} if there are $a(e,v)\ge 0$ for every $e\in E$ and $v\in e$ such that
    \begin{itemize}
        \item $a(e,v)+a(e,w)= \min\{m(v),m(w)\}$ for every $e=vw\in E$,
        \item $\sum_{v\in e} a(e,v)\ge \rho m(v)$ for every $v\in V$.
    \end{itemize}
\end{definition}

\begin{proposition}\label{pr:Flow}
    Let $H=(V,E)$ be a graph such that $\frac{|E|}{|V|}\ge\frac{|E[S]|}{|S|}$ for every non-empty $S\subseteq V$.
    Then the uniform distribution on $V$ is $\frac{|E|}{|V|}$-admissible.
\end{proposition}
\begin{proof}
    Let $G=(W,F,c)$ be an auxiliary directed graph with a capacity function $c:F\to\mathbb{R}_{\ge 0}$, where the vertex set is defined as $W=V\sqcup E\sqcup \{s,t\}$, the edges are $(e,v)\in F$ whenever $v\in e$, $(s,e)\in F$ and $(v,t)\in F$ for every $v\in V$ and $e\in E$, and the capacity is defined as $c(e,v)=|E|+1$, $c(s,e)=1$, and $c(v,t)=\frac{|E|}{|V|}$ for every edge in $F$.

    A \emph{cut in $G$} is a set $X\subseteq F$ that separates $s$ and $t$.
    A \emph{capacity of a cut} is defined as $\sum_{f\in X} c(f)$.
    Observe that $\{(s,e):e\in E\}$ and $\{(v,t):v\in V\}$ are cuts with capacity $|E|$.
    In particular, a minimum capacity cut cannot use any of the edges $(e,v)$, where $v\in V$, $e\in E$ and $v\in e$.
    Let $X\subseteq F$ be a minimum capacity cut in $G$, and write $X_V=\{v\in V:(v,t)\in X\}$ and $X_E=\{e\in E:(s,e)\in X\}$.
    Then we have
    $$\sum_{f\in X} c(f)=|X_V|\frac{|E|}{|V|}+|X_E|\ge |E[X_V]|+|X_E|\ge |E|,$$
    where the first inequality follows from our assumption.

    by the max--flow min--cut theorem there is a flow $\varphi:F\to \mathbb{R}_{\ge 0}$ in $G$ such that $\varphi\le c$ and $\sum_{e\in E}\varphi(s,e)=|E|$.
    This can only happen if $\varphi(s,e)=1$ and $\varphi(v,t)=\frac{|E|}{|V|}$ for every $v\in V$ and $e\in E$.
    Hence setting $a(e,v)=\frac{\varphi(e,v)}{|V|}$ for every $v\in V$ and $e\in E$ such that $v\in e$ works as required by the definition of a flow.
\end{proof}

\begin{definition}[Energy of a distribution]
    Let $H=(V,E)$ be a graph and $m$ be a distribution on $V$.
    Define the {\bf \text{energy of $m$}} as
    $$F_H(m)=\sum_{vw\in E} \left(\sqrt{m(v)}-\sqrt{m(w)}\right)^2.$$
\end{definition}

Observe that $0\le F_H(m)\le \sum_{vw\in E} (m(v)+m(w))\le d\sum_{v\in V} m(v)=d$ by our convention about the maximum degree of $H$.

\subsection{Good lifts}

\begin{definition}[Good lift]\label{def:GoodLift}
    Let $\rho>s>1$ and $\gamma,\alpha>0$.
    We say that a $k$-lift $H_1=(V_1,E_1)$ of $H_0=(V_0,E_0)$ is {\bf \text{$(\gamma,\alpha)$-good with respect to $(\rho,s)$}} if
    \begin{enumerate}
        \item for every $f:V_1\to \mathbb{R}$ and every $\rho$-admissible distribution $m$ on $V_0$ we have the inequality
        \begin{equation}\label{eq:GoodLiftOne}
            \sum_{vw\in E_0}\sqrt{m(v)\cdot m(w)}\sum_{\pi(xy)=vw}\left(f(x)-f(y)\right)^2\ge \gamma\sum_{v\in V_0} m(v)\sum_{\pi(x)=v}\left(f(x)-\bar{f}_v\right)^2,
        \end{equation}
        where $\bar{f}_v=\frac{1}{k}\sum_{\pi(x)=v} f(x)$,
        \item for every $A\subseteq V_1$ such that $\frac{1}{k}|\{x\in A:\pi(x)=v\}|<\alpha$ for every $v\in V_0$ we have
        $$\left|\left\{xy\in E_1:x,y\in A\right\}\right|\le s|A|.$$
    \end{enumerate}    
\end{definition}

\begin{remark}
    In case $H_0=(V_0,E_0)$ is a $d$-regular graph and $m_{V_0}$ is the uniform distribution on $V_0$, we have that condition 1 in Definition~21 is the Poincar\'e inequality for functions on $V_1$ with mean zero on each fiber.
    In particular, the optimal constant $\gamma$ in this inequality is $d$ minus the largest new adjacency eigenvalue of the lift $H_1$, see \cite[Section~6.2]{HLW2006}.

    If we allow loops and parallel edges and take $H_0$ to be a single vertex with $d$ loops, then a random $k$-lift of $H_0$ is a random $2d$-regular multigraph on $k$ vertices in the permutation model, see \cite[Section~7.3.1]{HLW2006}.
    In this case, condition~2 in Definition~21 reduces to the lossless expansion inequality $|E_1[A]|\leq s|A|$ for every $A\subseteq V_1$ with $|A|<\alpha k$, see \cite[Theorem~4.16(1)]{HLW2006}.
\end{remark}

The following is the main result of this section.

\begin{theorem}\label{thm:MainGoodLift}
    Let $d\ge 3$ and $\rho>s>1$
    Then there are $\gamma=\gamma(d,\rho,s),\alpha=\alpha(d,\rho,s)>0$ such that for every finite graph $H_0=(V_0,E_0)$ of degree at most $d$ we have that asymptotically almost surely, as $k\to\infty$, a random $k$-lift of $H_0$ is $(\gamma,\alpha)$-good with respect to $(\rho,s)$.
\end{theorem}

The main tool in the proof is the edge--vertex entropy inequality for random lifts that was proven by Backhausz, Gerencsér and Harangi \cite{BGH}.
We need their result in a slightly more general form, see Theorem~\ref{thm:EIBlackBox}.

Recall that if $H_1=(V_1,E_1)$ is a $k$-lift of $H_0=(V_0,E_0)$ and $c:V_1\to \{0,1\}$, then we define $\mu_{c,v}$ to be the distribution on $\{0,1\}$ that is induced by the restriction of $c$ to the fiber of $v\in V_0$, and $\mu_{c,e}$ to be the distribution on $\{0,1\}^2$ that is induced by the restriction of $c$ to the edges of $H_1$ that project to $e\in E_0$.
We denote as
$$\mathcal{H}(\mu)=-\sum_{i=1}^\ell\mu(\{i\})\log(\mu(\{i\}))$$
the entropy of a given distribution $\mu$ on a finite set $\{1,\dots,\ell\}$.
Finally, recall that the mutual information $\mathcal{I}(\mu_{c,vw})$ of an edge $vw\in E_0$ is defined as
$$\mathcal{I}(\mu_{c,vw})=\mathcal{H}(\mu_{c,v})+\mathcal{H}(\mu_{c,w})-\mathcal{H}(\mu_{c,vw}).$$
The edge--vertex entropy inequality for \emph{factors of iid of the $d$-regular tree} \cite{BGH} than reads as
\begin{equation}\label{eq:EI}
    \sum_{e\in E_0}\mathcal{I}(\mu_{c,e})\le \sum_{v\in V_0}\mathcal{H}(\mu_{c,v}).
\end{equation}
For our purposes, we need a finite weighted version of this result that holds simultaneously for all binary colorings $c$.
We allow a multiplicative slack $\lambda>1$ on the right-hand side of \eqref{eq:EI}.

\begin{theorem}\label{thm:EIBlackBox}
    Let $\lambda>1$, $H_0=(V_0,E_0)$ be a graph, and $H_1=(V_1,E_1)$ be a random $k$-lift of $H_0$.
    Then with probability tending to $1$ as $k\to\infty$, we have that
    \begin{equation}\label{eq:BlackBoxEntropyIneq}
        \sum_{vw\in E_0}\min\{u_v,u_w\} \mathcal{I}(\mu_{c,e})\le \lambda\cdot \sum_{v\in V_0} u_v\mathcal{H}(\mu_{c,v})
    \end{equation}
    holds simultaneously for every $c:V_1\to \{0,1\}$ and every assignment of non-negative weights $\{u_v\}_{v\in V_0}$.
\end{theorem}

In the remaining part of this section we prove Theorem~\ref{thm:MainGoodLift}.
Recall that $d\ge 3$ and $\rho>s>1$.
Set $\lambda=\frac{1+s}{2}$ and fix a $k$-lift $H_1$ that satisfies the conclusion of Theorem~\ref{thm:EIBlackBox}.
We show that $H_1$ also satisfies conditions 1 and 2 from Definition~\ref{def:GoodLift} with $\alpha,\gamma>0$ that depend only on $d,\rho,s$ and $\lambda$.

Recall that if $0\le p\le 1$, then $h(p)=-p\log(p)-(1-p)\log(1-p)$.
We start by stating an elementary lemma that is used in the proof of both conditions.

\begin{lemma}\label{lm:AuxEstimateLog}
    Let $0\le x\le 1$ and $0< y$.
    Then we have
    \begin{equation}\label{eq:ElIneq}
        -x\log(x)\le -x\log(y)+y-x.
    \end{equation}
\end{lemma}
\begin{proof}
    The claim clearly holds when $x=0$.
    Otherwise apply the inequality $\log(t)\le t-1$ to $t=\frac{y}{x}$.
\end{proof}

\subsection{Condition 1}
We first prove that condition 1 holds for characteristic functions.
Recall that $\lambda=\frac{1+s}{2}$.

\subsubsection{Characteristic functions}
Pick $1\ge\epsilon>0$ such that $(1-\epsilon)^2\rho>\lambda$, and choose $\epsilon\ge \delta>0$ such that $\phi(p)=\epsilon h(p)-h(\delta p)\ge 0$ for every $0\le p\le 1/2$.
Note that it is enough to have $h(\delta/2)<\epsilon h(1/2)$ as $\phi$ is concave in $[0,1/2]$ and $\phi(0)=0$.  

Fix $f:V_1\to \{0,1\}$.
For every $v\in V_0$, define
$$p_v=\min\{\mu_{f,v}(0),\mu_{f,v}(1)\} \ \text{ and } \ u_v=\frac{m(v)p_v}{h(p_v)}$$
whenever $p_v>0$ and $u_v=0$ otherwise.
For $vw\in E_0$, define
$$P_{vw}=\max\{p_v,p_w\} \ \text{ and } \ r_{vw}=\frac{|\{xy\in E_1:\pi(xy)=vw,\ f(x)\not= f(y)\}|}{k}.$$
Our aim is to show that there is $\kappa>0$ that only depends on $d,\rho$ and $\delta>0$ such that
\begin{equation}\label{eq:BinaryConditionOne}
    \sum_{vw\in E_0} \min\{m(v),m(w)\}r_{vw}\ge \kappa\sum_{v\in V_0}m(v)p_v
\end{equation}
which is a stronger form of \eqref{eq:GoodLiftOne} for characteristic functions as we have
$$p_v\ge p_v(1-p_v)=\frac{1}{k} \sum_{\pi(x)=v}(f(x)-\bar{f}_v)^2.$$

The constant $\delta>0$ serves as a threshold for contribution of edges.
Set
$$E_{low}=\{e\in E_0:r_e\le \delta P_e\} \ \text{ and } \ E_{high}=\{e\in E_0: r_e>\delta P_e\}.$$

\begin{proposition}
    We have
    $$\min\{u_v,u_w\}\mathcal I(\mu_{c,vw}) \ge(1-\varepsilon)^2\min\{m_v,m_w\}P_{vw}$$
    for every $vw\in E_{low}$.
\end{proposition}
\begin{proof}
    Let $P_{vw}=p_v\ge p_w$, and observe that $|p_v-p_w|\le r_{vw}$.
    We may assume that $p_v>0$ as the claim is trivial otherwise.
    This implies that
    $$\min\{u_v,u_w\}=\min\left\{\frac{m(v)p_v}{h(p_v)},\frac{m(w)p_w}{h(p_w)}\right\}\ge (1-\epsilon)\min\{m(v),m(w)\}\frac{p_v}{h(p_v)}.$$
    
    Next, we claim that
    $$\mathcal{I}(\mu_{c,vw})=h(p_v)+h(p_w)-\mathcal{H}(\mu_{c,vw})\ge h(p_v)-h(r_e).$$
    Indeed, we have
    \begin{equation*}
        \begin{split}
            h(r_e)= & \ h\left(\mu_{c,vw}(1,0)+\mu_{c,vw}(0,1)\right)\\
            \ge & \ \mu_{c,w}(0)\,h\left(\frac{\mu_{c,vw}(1,0)}{\mu_{c,w}(0)}\right)+\mu_{c,w}(1)\,h\left(\frac{\mu_{c,vw}(0,1)}{\mu_{c,w}(1)}\right)\\
            = & \ \mathcal H(\mu_{c,vw})-h(p_w),
        \end{split}
    \end{equation*}
    where the inequality follows from the fact that $h$ is concave and the last equality is the definition of conditional entropy.
    This implies by our choice of $\delta>0$ that
    $$\mathcal{I}(\mu_{c,vw})\ge (1-\epsilon)h(p_v).$$
    Multiplying these two inequalities give the claim.   
\end{proof}

Now we use the assumption that $m$ is $\rho$-admissible as follows
\begin{equation*}
    \begin{split}
        \rho\sum_{v\in V_0}m(v)p_v\le & \ \sum_{v\in V_0}p_v\sum_{v\in e} a(e,v)=\sum_{vw\in E_0}(a(vw,v)p_v+a(vw,w)p_w)\\
        \le & \ \sum_{vw\in E_0}\min\{m(v),m(w)\}P_{vw}  
    \end{split}
\end{equation*}

Finally, we have all the ingredients.
We can write
\begin{equation*}
    \begin{split}
        \rho\sum_{v\in V_0}m(v)p_v\le & \ \sum_{vw\in E_0}\min\{m(v),m(w)\}P_{vw}\\
        = & \ \sum_{vw\in E_{low}}\min\{m(v),m(w)\}P_{vw}+\sum_{vw\in E_{high}}\min\{m(v),m(w)\}P_{vw}\\
        \le & \ \frac{1}{(1-\epsilon)^2}\sum_{vw\in E_0}\min\{u_v,u_w\}\mathcal{I}(\mu_{f,vw})+\frac{1}{\delta}\sum_{vw\in E_0}\min\{m(v),m(w)\}r_{vw}\\
        \le & \ \frac{\lambda}{(1-\epsilon)^2}\sum_{v\in V_0} u_vh(p_v)+\frac{1}{\delta}\sum_{vw\in E_0}\min\{m(v),m(w)\}r_{vw}\\
        = & \ \frac{\lambda}{(1-\epsilon)^2}\sum_{v\in V_0} m(v)p_v+\frac{1}{\delta}\sum_{vw\in E_0}\min\{m(v),m(w)\}r_{vw}
    \end{split}
\end{equation*}
This gives \eqref{eq:BinaryConditionOne} with $\kappa=\delta\left(\rho-\frac{\lambda}{(1-\epsilon)^2}\right)$, which depend only on $\rho$ and $s$.

It will be useful to employ the following consequence of \eqref{eq:BinaryConditionOne}.
Namely,
\begin{equation}\label{eq:Upgrade}
    \begin{split}
        \sum_{vw\in E_0}\min\{m(v),m(v)\}\sum_{\substack{\pi(xy)=vw\\ xy\in E_1}} |c(x)-c(y)|= & \ k\sum_{vw\in E_0}\min\{m(v),m(v)\}r_{vw}\\
        \ge & \ k\kappa\sum_{v\in V_0}m(v)p_v\\
        \ge & \ k\kappa\sum_{v\in V_0}m(v)p_v(1-p_v)\\
        = & \ \frac{\kappa}{2k}\sum_{v\in V_0}m(v)\sum_{\pi(x)=\pi(y)=v} |c(x)-c(y)|
    \end{split}
\end{equation}
that holds for any $c:V_1\to \{0,1\}$.

\subsubsection{General functions}
A standard argument shows that by replacing a general function $f:V_1\to \mathbb{R}$ with $g(x)=f(x)-\bar{f}_{\pi(x)}$ for every $x\in V_1$, we do not increase the left-hand side of \eqref{eq:GoodLiftOne} and preserves the right-hand side.
Hence, it is enough to show that \eqref{eq:GoodLiftOne} holds for some $\gamma(d,\rho,s)>0$ under the assumption that $\bar{f}_v=0$ for every $v\in V_0$ .

For $t\in \mathbb{R}$ and $x\in V_1$, define $c_t(x)=1$ if $f(x)>t$ and $0$ otherwise.
By \eqref{eq:Upgrade}, we have
\begin{equation}\label{eq:Discretizing}
    \sum_{vw\in E_0}\min\{m(v),m(v)\}\sum_{\substack{\pi(xy)=vw\\ xy\in E_1}} |c_t(x)-c_t(y)|\ge\frac{\kappa}{2k}\sum_{v\in V_0} m(v)\sum_{\substack{\pi(x)=\pi(y)=v}}|c_t(x)-c_t(y)|
\end{equation}
holds for every $t\in \mathbb{R}$.
We view both sides of \eqref{eq:Discretizing} as function of $t\in \mathbb{R}$, multiple them by $2|t|$ and integrate over $t\in (-\infty,\infty)$.
Using the elementary inequalities
$$\frac{1}{2}(b-a)^2\le \int_{\min\{a,b\}}^{\max\{a,b\}}2|t| \ dt\le |b-a|(|b|+|a|)$$
that hold for every $a, b\in \mathbb{R}$, we estimate the integrals as follows.

For every $v\in V_0$, we have
\begin{equation*}
    \begin{split}
        \sum_{\substack{\pi(x)=\pi(y)=v}}\int_{-\infty}^\infty2|t||c_t(x)-c_t(y)|\ dt= & \ \sum_{\substack{\pi(x)=\pi(y)=v}}\int_{\min\{f(x),f(y)\}}^{\max\{f(x),f(y)\}} 2|t|\ dt\\
        \ge & \ \frac{1}{2}\sum_{\pi(x)=v}\sum_{\pi(y)=v} (f(x)-f(y))^2\\
        = & \ k\sum_{\pi(x)=v}f(x)^2,
    \end{split}
\end{equation*}
where the last equality follows from the assumption that $\bar{f}_v=0$.

Similarly, for every $vw\in E_0$, we have
$$\sum_{\substack{\pi(xy)=vw\\ xy\in E_1}} \int_{-\infty}^\infty 2|t||c_t(x)-c_t(y)| \ dt\le \sum_{\substack{\pi(xy)=vw\\ xy\in E_1}} |f(x)-f(y)|(|f(x)|+|f(y)|).$$

Applying the Cauchy--Schwartz inequality, we have
\begin{equation}
    \begin{split}
        &\sum_{vw\in E_0}\min\{m(v),m(w)\}\sum_{\pi(xy)=vw}|f(x)-f(y)|(|f(x)|+|f(y)|)\\
        &\le\left(\sum_{vw\in E_0}\min\{m(v),m(w)\}\sum_{\pi(xy)=vw}(f(x)-f(y))^2\right)^{1/2}\\
        &\quad\cdot\left(\sum_{vw\in E_0}\min\{m(v),m(w)\} \sum_{\pi(xy)=vw}(|f(x)|+|f(y)|)^2\right)^{1/2}.
    \end{split}
\end{equation}
Finally, note that as the degrees of $H_0$ are bounded by $d$, we have
$$\sum_{vw\in E_0}\min\{m(v),m(w)\} \sum_{\pi(xy)=vw}(|f(x)|+|f(y)|)^2\le 2d\sum_{v\in V_0}m(v) \sum_{\pi(x)=v}f(x)^2.$$
Combining these estimates, together with the fact that $\sqrt{ab}\ge \min\{a,b\}$ for every $a,b\ge 0$, yields
$$\sum_{vw\in E_0}\sqrt{m(v)\cdot m(w)}\sum_{\pi(xy)=vw}\left(f(x)-f(y)\right)^2\ge \frac{\kappa^2}{8d}\sum_{v\in V_0} m(v)\sum_{\pi(x)=v}f(x)^2$$
as desired.

\subsection{Condition 2}
Recall that $\lambda=\frac{1+s}{2}$ and pick $1>\alpha=\alpha(d,\rho,s)>0$ such that $\lambda+\frac{\lambda+2d}{\log(1/\alpha)}\le s$.
Let $A\subseteq V_1$ satisfy the assumption of condition 2 for $\alpha>0$.
Set
$$p_v=\frac{|A\cap \pi^{-1}(v)|}{k}, \ \ q_e=\frac{|E_1[A]\cap \pi^{-1}(e)|}{k}, \ \text{ and } \ u_v=-\frac{1}{\log(p_v)}$$
for every $v\in V_0$ and $e\in E_0$, where we set $u_v=0$ whenever $p_v=0$.
We apply Theorem~\ref{thm:EIBlackBox} to $c={\bf 1}_A$.
The choice of weights $(u_v)_{v\in V_0}$ is motivated by the fact that, for sufficiently small fiber densities, the weighted vertex entropies approximate the vertex densities, while the weighted mutual information provides a lower bound on the edge densities up to a small additive error.

\begin{proposition}\label{pr:VertexEstimate}
    Let $v\in V_0$.
    Then we have
    $$p_v\le u_v\mathcal{H}(\mu_{c,v})=p_v+(1-p_v)\frac{\log(1-p_v)}{\log(p_v)}\le \left(1+\frac{1}{\log(1/\alpha)}\right)p_v.$$
\end{proposition}
\begin{proof}
    This follows from $-p_v\log(p_v)\le h(p_v)$, the assumption that $p_v<\alpha$ and Lemma~\ref{lm:AuxEstimateLog} applied with $x=1-p_v$ and $y=1$.
\end{proof}

\begin{proposition}\label{pr:EdgeEstimate}
    Let $vw\in E_0$ and assume $0\le p_v\le p_w$.
    Then
    $$\mathcal{I}(\mu_{c,e})\ge -q_e\log(p_v)-2(p_v+p_w).$$
\end{proposition}
\begin{proof}
    We may assume that $p_v>0$, since otherwise $q_e=0$ and the claim is trivial.
    We have
    $$\mathcal{I}(\mu_{c,vw})=h(p_v)+h(p_w)-\mathcal{H}(\mu_{c,vw})\ge -p_v\log(p_v)-p_w\log(p_w)-\mathcal{H}(\mu_{c,vw}).$$
    Applying Lemma~\ref{lm:AuxEstimateLog} to each term in the definition of $\mathcal{H}(\mu_{c,vw})$, we get
    $$\mathcal{H}(\mu_{c,vw})\le q_e\log(p_v)-p_v\log(p_v)-p_w\log(p_w)+p_v+2p_w,$$
    which implies the claim.
\end{proof}

Putting Propositions~\ref{pr:VertexEstimate} and \ref{pr:EdgeEstimate} together, we get
\begin{equation*}
    \begin{split}
        \frac{|E_1[A]|}{k}= & \ \sum_{e\in E_0} q_e\le \sum_{vw\in E_0} \min\{u_v,u_w\}\left(\mathcal{I}(\mu_{c,vw})+2(p_v+p_w)\right)\\
        \le & \ \lambda\sum_{v\in V_0} u_v\mathcal{H}(\mu_{c,v})+\frac{2d}{\log(1/\alpha)}\sum_{v\in V_0} p_v\\
        \le & \ \left(\lambda+\frac{\lambda+2d}{\log(1/\alpha)}\right)\sum_{v\in V_0}p_v
        \le s\frac{|A|}{k}
    \end{split}
\end{equation*}
as desired.

\subsection{Increment of relative entropy in good lifts}

Throughout the section we fix $\rho>s> 1$.
Let $H_1=(V_1,E_1)$ be a $k$-lift of $H_0=(V_0,E_0)$ and $m_1$ be a distribution on $V_1$, not necessarily $\rho$-admissible.
We call the distribution $m_0$ on $V_0$, defined as
$$m_0(v)=\sum_{\pi(x)=v} m_1(x)$$
for every $v\in V_0$ the {\bf \emph{projection of $m_1$ to $V_0$}}.

\begin{theorem}\label{thm:IncBound}
    Let $\rho>s>1$, $d\ge3$ and $\gamma,\alpha>0$.
    Then there is $C_{\rho,s,d,\gamma,\alpha}>0$ such that the following holds.
    Let $H_1=(V_1,E_1)$ be a $k$-lift of $H_0=(V_0,E_0)$ that is $(\gamma,\alpha)$-good with respect to $(\rho,s)$, $m_1$ be a $\rho$-admissible distribution on $V_1$ and $m_0$ be a the projection of $m_1$ ot $V_0$.
    Then
    $$D_{H_1}(m_1)-D_{H_0}(m_0)\le C_{\rho,s,d,\gamma,\alpha}\cdot(F_{H_1}(m_1)-F_{H_0}(m_0))$$
\end{theorem}

We start with a key observation about $\rho$-admissible distributions.

\begin{claim}\label{cl:ProjAdmis}
    Let $k\in \mathbb{N}$, $H_0$ be a graph, $H_1$ be a $k$-lift of $H_0$, and $m_1$ be a $\rho$-admissible distribution on $V_1$.
    Then the distribution $m_0$ that is the projection of $m_1$ to $V_0$ is a $\rho$-admissible distribution on $H_0$.
\end{claim}
\begin{proof}
    Define
    $$\tilde{a}_0(vw,v)=\sum_{\substack{\pi(x)=v\\ \pi(xy)=vw}} a_1(xy,x)$$
    for every $vw\in E_0$, where $a_1$ is as in the definition of $\rho$-admissible distribution for $m_1$.
    Then
    \begin{equation}\label{eq:Basic}
    \begin{split}\tilde{a}_0(vw,v)+\tilde{a}_0(vw,w)= & \ \sum_{\substack{\pi(xy)=vw}} (a_1(xy,x)+a_1(xy,y))\le\sum_{\substack{\pi(xy)=vw}}\min\{m_1(x),m_1(y)\}\\
    \le & \ \min\{m_0(v),m_0(w)\}.
    \end{split}
    \end{equation}
    By enlarging $\tilde{a}_0$ to $a_0$ if necessary, we may assume that we have an equalitybetween the first and last term in \eqref{eq:Basic}. 
    Consequently, we have
    $$\sum_{v\in e} a_0(e,v)\ge\sum_{v\in e}\sum_{\substack{\pi(x)=v\\ \pi(xy)=e}} a_1(xy,x)\ge \rho \sum_{\pi(x)=v}m_1(x)=\rho m_0(v)$$
    for every $v\in V_0$ as desired.
\end{proof}

Let $m_0$ be a projection of a distribution $m_1$ to $V_0$.
Define
$$t_x=k\frac{m_1(x)}{m_0(\pi(x))}$$
for every $x\in V_1$ such that $m_0(\pi(x))>0$, and $t_x=1$ otherwise.
The value $t_x$ measures the divergence of $m_1(x)$ from the average along the fiber.
For $a\ge 0$, define $W_a=\{x\in V_1:t_x>a\}$.
Observe that $\sum_{\pi(x)=v} t_x=k$ for every $v\in V_0$ and that
\begin{equation}\label{eq:EntropyDiff}
    D_{H_1}(m_1)-D_{H_0}(m_0)=\sum_{v\in V_0} \frac{m_0(v)}{k}\sum_{\pi(x)=v}t_{x}\log(t_{x}),
\end{equation}
where the equality follows directly from definitions.

\begin{proposition}\label{pr:IncEntrBasicBound}
    For every $T\ge 4$, there is $C_T>0$ such that if $H_1$ is a $k$-lift of $H_0$, $m_1$ is a distribution on $V_1$ and $m_0$ is the projection of $m_1$ to $V_0$, then
    \begin{equation}\label{eq:IncEnt}
        D_{H_1}(m_1)-D_{H_0}(m_0)\le C_T\sum_{v\in V_0}\frac{m_0(v)}{k}\sum_{\pi(x)=v}\left(\sqrt{t_x}-1\right)^2+\int_{T}^\infty m_1(W_u) \frac{du}{u}.
    \end{equation}
\end{proposition}
\begin{proof}
    Set $C_T=4\log(T)$.
    By the definition, we have $\sum_{\pi(x)=v}^k(t_x-1)=0$ for every $v\in V_0$.
    In particular, the right-hand side of \eqref{eq:EntropyDiff} is equal to
    $$\sum_{v\in V_0} \frac{m_0(v)}{k}\sum_{\pi(x)=v}(t_{x}\log(t_{x})-t_x+1).$$
    
    Let $t_x> T$.
    Then we have
    $$t_{x}\log(t_{x})-t_x+1\le t_x\log(T)+t_x\log(t_x/T)\le C_T(\sqrt{t_x}-1)^2+t_x\log(t_x/T).$$
    If $4\le t_x\le T$, we have
    $$t_{x}\log(t_{x})-t_x+1\le t_x\log(T)\le C_T(\sqrt{t_x}-1)^2$$
    as $t_x\le 4(\sqrt{t_x}-1)^2$ in the interval $4\le t_x\le T$.
    Finally, observe that in the interval $0\le t_x<4$, we have that
    $$4(\sqrt{t_x}-1)^2-t_x\log(t_x)+t_x-1\ge 0$$
    as the function on the left-hand side is convex and attains its minimum at $1$, where it has derivative equal to $0$.

    This shows
    $$D_{H_1}(m_1)-D_{H_0}(m_0)\le C_T\sum_{v\in V_0}\frac{m_0(v)}{k}\sum_{\pi(x)=v}\left(\sqrt{t_x}-1\right)^2+\sum_{v\in V_0}\frac{m_0(v)}{k}\sum_{\substack{\pi(x)=v\\[2pt]t_x>T}} t_x\log\left(\frac{t_x}{T}\right).$$
    To finish the proof, we write
    \begin{equation}
        \begin{split}
            \sum_{v\in V_0}\frac{m_0(v)}{k}\sum_{\substack{\pi(x)=v\\[2pt]t_x>T}} t_x\log\left(\frac{t_x}{T}\right)= & \ \sum_{t_x> T} m_1(x)\log\left(\frac{t_x}{T}\right)\\
            = & \ \sum_{x\in W_T}m_1(x)\int_{T}^{t_x}\frac{du}{u}=\int_{T}^\infty m_1(W_u)\frac{du}{u},
        \end{split}
    \end{equation}
    which gives the claim.
\end{proof}

Our aim is to bound both terms on the right-hand side of \eqref{eq:IncEnt} in terms of $F_{H_1}(m_1)-F_{H_0}(m_0)$.
We start by expressing the energy increment in terms of $\{t_x\}_{x\in V_1}$.

\begin{proposition}\label{pr:EnergyIncreaseForm}
    Let $H_1$ be a $k$-lift of $H_0$, $m_1$ be a distribution on $V_1$ and $m_0$ be the projection of $m_1$ to $V_0$.
    Then
    \begin{equation}\label{eq:IncEne}
        F_{H_1}(m_1)-F_{H_0}(m_0)=\sum_{vw\in E_0} \sqrt{\frac{m_0(v)}{k}\cdot \frac{m_0(w)}{k}}\sum_{\substack{xy\in E_1\\ \pi(xy)=vw}}\left(\sqrt{t_x}-\sqrt{t_y}\right)^2.
    \end{equation}
\end{proposition}
\begin{proof}
    We have
    \begin{equation}
        \begin{split}
            F_{H_1}(m_1)-F_{H_0}(m_0)= & \ \sum_{xy\in E_1} \left(\sqrt{m_1(x)}-\sqrt{m_1(y)}\right)^2-\sum_{vw\in E_0} \left(\sqrt{m_0(v)}-\sqrt{m_0(w)}\right)^2\\
            = & \ \sum_{vw\in E_0} 2\sqrt{m_0(v)m_0(w)}\left(1-\frac{1}{k}\sum_{\pi(xy)=vw}\sqrt{t_xt_y}\right)\\
            = & \ \sum_{vw\in E_0} \sqrt{\frac{m_0(v)}{k}\cdot \frac{m_0(w)}{k}}\sum_{\pi(xy)=vw}\left(\sqrt{t_x}-\sqrt{t_y}\right)^2
        \end{split}
    \end{equation}
    and the claim follows.
\end{proof}

\subsection{Step one}

\begin{proposition}\label{pr:StepOneBound}
    Let $\gamma,\alpha>0$, $H_1=(V_1,E_1)$ be a $(\gamma,\alpha)$-good $k$-lift of $H_0=(V_0,E_0)$, $m_1$ be a $\rho$-admissible distribution on $V_1$ and $m_0$ be the projection of $m_1$ to $V_0$.
    Then
    $$\sum_{v\in V_0}\frac{m_0(v)}{k}\sum_{\pi(x)=v}\left(\sqrt{t_x}-1\right)^2\le \frac{2}{\gamma}\Delta F$$
\end{proposition}
\begin{proof}
    Let $f:V_1\to \mathbb{R}$ be defined as $f(x)=\sqrt{t_x}$ for every $x\in V_1$.
    Then we have by the definition of a good lift \eqref{eq:GoodLiftOne} that
    $$\sum_{v\in V_0}\frac{m_0(v)}{k}\sum_{\pi(x)=v}\left(\sqrt{t_x}-\bar{f}_v\right)^2\le \frac{1}{\gamma}\Delta F$$
    as $m_0$ is $\rho$-admissible by Claim~\ref{cl:ProjAdmis}.
    Expanding the expressions, we get
    $$\frac{1}{k}\sum_{\pi(x)=v}\left(\sqrt{t_x}-\bar{f}_v\right)^2=1-\bar{f}^2_v \ \text{ and } \ \frac{1}{k}\sum_{\pi(x)=v}\left(\sqrt{t_x}-1\right)^2=2(1-\bar{f}_v).$$
    As $0\le \bar{f}_v\le 1$ by the Cauchy--Schwartz inequality, we have
    $$2\sum_{v\in V_0}m_0(v)(1-\bar{f}_v)\le 2\sum_{v\in V_0}m_0(v)(1-\bar{f}^2_v)$$
    and the claim follows.
\end{proof}

\subsection{Step two}

For $a\ge T>0$, we define $E_a\subseteq E_1$ to be the set of edges spanned by $W_a=\{x\in V_1:t_x> a\}$ and
$$E_{> a}=\{xy\in E_1: t_x>a \text{ or } t_y>a\}.$$

\begin{proposition}\label{pr:StepTwoBasic}
    Let $\gamma,\alpha>0$, $H_1=(V_1,E_1)$ be a $(\gamma,\alpha)$-good $k$-lift of $H_0=(V_0,E_0)$, $m_1$ be a $\rho$-admissible distribution on $V_1$, and $T>0$ be such that $1/T\le \alpha$.
    Then
    $$(\rho-s)\int_{T}^\infty m_1(W_u)\frac{du}{u}\le \sum_{xy\in E_{>T}} \min\{m_1(x),m_1(y)\}\left|\log\left(\frac{t_x}{t_y}\right)\right|.$$
\end{proposition}
\begin{proof}
    Observe that if $u\ge T$, then $|W_u\cap \pi^{-1}(v)|< \frac{k}{u}\le k\alpha$.
    Consequently, as $H_1$ is a $(\gamma,\alpha)$-good $k$-lift of $H_0$, we have that $|E[U]|\le s|U|$ for every $U\subseteq W_u$.
    
    \begin{claim}\label{cl:Aux}
        We have
        $$\sum_{xy\in E_u} \min\{m_1(x),m_1(y)\}\le sm_1(W_u).$$
    \end{claim}
    \begin{proof}
        Let $U_r=\{x\in W_u:m_1(x)\ge r\}$.
        We have
        $$\sum_{xy\in E_u} \min\{m_1(x),m_1(y)\}=\int_0^\infty |E[U_r]| \ dr\le s\int_0^\infty |U_r| \ dr=sm_1(W_u)$$
        as desired.
    \end{proof}

    As $m_1$ is $\rho$-admissible, we have
    $$\rho m_1(W_u)\le \sum_{x\in W_u}\sum_{x\in g} a(g,x)\le \sum_{xy\in E_{>u}}\min\{m_1(x),m_1(y)\}.$$
    Using Claim~\ref{cl:Aux}, this gives
    \begin{equation}\label{eq:RhoS}
        (\rho-s)m_1(W_u)\le \sum_{xy\in E_{>u}\setminus E_u} \min\{m_1(x),m_1(y)\}.
    \end{equation}
    Orienting each $xy\in E_{>T}$ such that $t_x\ge t_y$ and integrating \eqref{eq:RhoS} gives
    \begin{equation}
        \begin{split}
            (\rho-s)\int_{T}^\infty m_1(W_u)\frac{du}{u}\le & \  \sum_{x,y\in E_{>T}}\min\{m_1(x),m_1(y)\}\int_{\max\{T,t_y\}}^{t_x}\frac{du}{u}\\
        = & \ \sum_{x,y\in E_{>T}}\min\{m_1(x),m_1(y)\}\log\left(\frac{t_x}{\max\{T,t_y\}}\right)\\
        \le & \  \sum_{x,y\in E_{>T}}\min\{m_1(x),m_1(y)\}\left|\log\left(\frac{t_x}{t_y}\right)\right|
        \end{split}
    \end{equation}
    as desired.    
\end{proof}

\begin{proposition}\label{pr:StepTwoBound}
    Let $\gamma,\alpha>0$, $H_1=(V_1,E_1)$ be a $(\gamma,\alpha)$-good $k$-lift of $H_0=(V_0,E_0)$, $m_1$ be a $\rho$-admissible distribution on $V_1$, and $T\ge 4$.
    Then
    $$\sum_{xy\in E_{>T}} \min\{m_1(x),m_1(y)\}\left|\log\left(\frac{t_x}{t_y}\right)\right|\le 4\sqrt{\frac{2d}{\gamma}}\Delta F.$$
\end{proposition}
\begin{proof}
    Let us use the convention that writing $xy\in E_1$ means that $t_x\ge t_y$.
    Define $b_{xy}=\min\{m_1(x),m_1(y)\}$.
    
    By the Cauchy--Schwartz inequality, we have
    $$\sum_{xy\in E_{>T}} b_{xy}\log\left(\frac{t_x}{t_y}\right)\le \left(\sum_{xy\in E_{>T}} b_{xy}\right)^{1/2}\cdot\left(\sum_{xy\in E_{>T}} b_{xy}\log^2\left(\frac{t_x}{t_y}\right)\right)^{1/2}.$$
    We estimate both factors separately.

    For the first one, note that
    \begin{equation*}
        \begin{split}
            \sum_{xy\in E_{>T}} b_{xy}\le & \  \sum_{xy\in E_{>T}}m_1(x)\le d\sum_{x\in W_T}m_1(x)\\
            = & \ d\sum_{v\in V_0} \frac{m_0(v)}{k}\sum_{\substack{\pi(x)=v\\t_x>T}}t_x
            \le  4d\sum_{v\in V_0} \frac{m_0(v)}{k}\sum_{\substack{\pi(x)=v\\t_x>T}}(\sqrt{t_x}-1)^2\\
            \le & \ \frac{8d}{\gamma}(F_{H_1}(m_1)-F_{H_0}(m_0)),
        \end{split}
    \end{equation*}
    where the third inequality follows from $t_x>T\ge 4$, and the last one is Proposition~\ref{pr:StepOneBound}.

    For the second factor, we employ the inequality between the geometric and logarithmic means, see e.g. \cite{Carlson1972}.

    \begin{claim}\label{cl:Ineq}
        Let $a,b\ge0$, then
        $$\sqrt{ab}\log^2\left(\frac ab\right)\le 4(\sqrt a-\sqrt b)^2.$$
    \end{claim}

    Now the proof is finished as follows
    \begin{equation*}
        \begin{split}
            \sum_{xy\in E_{>T}} b_{xy}\log^2\left(\frac{t_x}{t_y}\right)\le & \  \sum_{vw\in E_0} \sqrt{\frac{m_0(v)}{k}\cdot\frac{m_0(w)}{k}}\sum_{\substack{xy\in E_1\\\pi(xy)=vw}} \sqrt{t_xt_y}\log^2\left(\frac{t_x}{t_y}\right)\\
            \le & \ 4\sum_{vw\in E_0} \sqrt{\frac{m_0(v)}{k}\cdot\frac{m_0(w)}{k}}\sum_{\substack{xy\in E_1\\\pi(xy)=vw}} \left(\sqrt{t_x}-\sqrt{t_y}\right)^2\\
            = & \ 4(F_{H_1}(m_1)-F_{H_0}(m_0)),
        \end{split}
    \end{equation*}
    where the inequality follows from Claim~\ref{cl:Ineq} and the last equality is Proposition~\ref{pr:EnergyIncreaseForm}.
\end{proof}

\subsection{Proof of Theorem~\ref{thm:IncBound}}
Let $T=\max\{4,1/\alpha\}$, and observe that $1/T\le\alpha$.
Then by a combination of Proposition~\ref{pr:IncEntrBasicBound},~\ref{pr:StepOneBound},~\ref{pr:StepTwoBasic} and \ref{pr:StepTwoBound}, we get that
$$\Delta D\le \frac{2C_T}{\gamma}\Delta F+\frac{4}{\rho-s}\sqrt{\frac{2d}{\gamma}}\Delta F,$$
where the constant $C_T$ from Proposition~\ref{pr:IncEntrBasicBound} depends only on $T$, and consequently only on $\alpha>0$.
Hence setting
$$C_{\rho,s,d,\gamma,\alpha}=\frac{2C_T}{\gamma}+\frac{4}{\rho-s}\sqrt{\frac{2d}{\gamma}}$$
works as required.

\subsection{Proof of Theorem~\ref{thm:MainLosslessExp}}
Recall that $d\ge 3$ is fixed.
Define $\rho_n=1+1/(n+1)$, $s_n=1+1/(2n+2)$, and let $\gamma_n=\gamma(d,\rho_n,s_n),\alpha_n=\alpha(d,\rho_n,s_n)>0$ be as in Theorem~\ref{thm:MainGoodLift}.
We recursively choose an increasing sequence of integers $(k_n)_{n\in\mathbb{N}}$, with $k_n\geq 2$, such that for every $n\in\mathbb{N}$ and every graph $H$ on $(d+1)\prod_{j=0}^{n-1}k_j$ vertices, the probability that a random $k_n$-lift of $H$ fails to be $(\gamma_i,\alpha_i)$-good with respect to $(\rho_i,s_i)$ for at least one $0\leq i\leq n$ is at most $\frac{1}{2^n}$.

Indeed, let $(H_n)_{n\in \mathbb{N}}$ be a generic sequence as in Theorem~\ref{thm:MainLosslessExp}, where $H_n=(V_n,E_n)$, $\epsilon>0$ and $1+\epsilon>\rho_i>1$ for some $i\in \mathbb{N}$.
By Borel--Cantelli lemma, there is $n_0\in \mathbb{N}$ such that for every $n\ge n_0$ we have that $H_{n+1}$ is a $k_n$-lift of $H_n$ that is $(\gamma_i,\alpha_i)$-good with respect to $(\rho_i,s_i)$.

Let $n\ge n_0$ and $\emptyset\not=A\subseteq V_n$ be such that $|E[A]|\ge (1+\epsilon)|A|$.
Take $S\subseteq A$ that maximizes the fraction $\frac{|E[S]|}{|S|}$.
By Proposition~\ref{pr:Flow}, the uniform distribution $m_S$ on $S$ is $\rho_i$-admissible.
Set $m_S=m_n$ and denote as $m_i$ the projection of $m_n$ to $V_i$ for every $n_0\le i\le m$.
By a repeated application of Theorem~\ref{thm:IncBound}, with the constant $C_{\rho_i,s_i,d}=C_{\rho_i,s_i,d,\gamma_i,\alpha_i}$ not depending on $n$, we conclude that 
$$D_{H_n}(m_S)-D_{H_{n_0}}(m_{n_0})\le C_{\rho_i,s_i,d}\cdot F_{H_n}(m_S)\le C_{\rho_i,s_i,d}\cdot d.$$
By Claim~\ref{cl:BasicEntropySize}, we have
$$\frac{|A|}{|V_n|}\ge \frac{|S|}{|V_n|}=\exp\{-D_{H_n}(m_S)\}\ge\exp\{-C_{\rho_i,s_i,d}\cdot d-D_{H_{n_0}}(m_{n_0})\}.$$
Note that the exponent on the right-hand side is bounded from below by $-C_{\rho_i,s_i,d}\cdot d-\log(|V_{n_0}|)$ which is independent of $n\ge n_0$.
This gives a uniform lower bound for $n\ge n_0$ on the size of sets $A\subseteq V_n$ such that $|E[A]|\ge(1+\epsilon)|A|$.
In particular, taking
$$\delta=\frac{1}{2}\exp\{-C_{\rho_i,s_i,d}\cdot d-\log(|V_{n_0}|)\}$$
works as required.

\bibliographystyle{plain}
\bibliography{bibexport}

@article{Carlson1972,
  author  = {Carlson, B. C.},
  title   = {The Logarithmic Mean},
  journal = {The American Mathematical Monthly},
  volume  = {79},
  number  = {6},
  pages   = {615--618},
  year    = {1972},
  doi     = {10.2307/2317088}
}

@article{BGH,
  author  = {Backhausz, {\'A}gnes and Gerencs{\'e}r, Bal{\'a}zs
             and Harangi, Viktor},
  title   = {Entropy inequalities for factors of {IID}},
  journal = {Groups, Geometry, and Dynamics},
  volume  = {13},
  number  = {2},
  pages   = {389--414},
  year    = {2019},
  doi     = {10.4171/GGD/492}
}

@misc{CMP,
  author       = {Cs{\'o}ka, Endre and Mester, P{\'e}ter
                  and Pete, G{\'a}bor},
  title        = {Quantitative indistinguishability and sparse
                  and dense clusters in factor of {IID}
                  percolations},
  howpublished = {arXiv:2512.07740},
  year         = {2025}
}

@book{Kechris,
  author    = {Kechris, Alexander S.},
  title     = {Classical Descriptive Set Theory},
  series    = {Graduate Texts in Mathematics},
  volume    = {156},
  publisher = {Springer-Verlag},
  address   = {New York},
  year      = {1995},
  doi       = {10.1007/978-1-4612-4190-4}
}

@article{FM,
  author  = {Feldman, Jacob and Moore, Calvin C.},
  title   = {Ergodic equivalence relations, cohomology,
             and {von Neumann} algebras. {I}},
  journal = {Transactions of the American Mathematical Society},
  volume  = {234},
  number  = {2},
  pages   = {289--324},
  year    = {1977},
  doi     = {10.1090/S0002-9947-1977-0578656-4}
}

@article{DJK,
  author  = {Dougherty, R. and Jackson, S.
             and Kechris, A. S.},
  title   = {The structure of hyperfinite {Borel}
             equivalence relations},
  journal = {Transactions of the American Mathematical Society},
  volume  = {341},
  number  = {1},
  pages   = {193--225},
  year    = {1994},
  doi     = {10.1090/S0002-9947-1994-1149121-0}
}

@article{CM,
  author  = {Conley, Clinton T. and Miller, Benjamin D.},
  title   = {Measure reducibility of countable {Borel}
             equivalence relations},
  journal = {Annals of Mathematics},
  volume  = {185},
  number  = {2},
  pages   = {347--402},
  year    = {2017},
  doi     = {10.4007/annals.2017.185.2.1}
}

@article{KST,
  author  = {Kechris, Alexander S. and Solecki, S{\l}awomir
             and Todorcevic, Stevo},
  title   = {{Borel} chromatic numbers},
  journal = {Advances in Mathematics},
  volume  = {141},
  number  = {1},
  pages   = {1--44},
  year    = {1999},
  doi     = {10.1006/aima.1998.1771}
}

@article{HLS,
  author  = {Hatami, Hamed and Lov{\'a}sz, L{\'a}szl{\'o}
             and Szegedy, Bal{\'a}zs},
  title   = {Limits of locally--globally convergent graph sequences},
  journal = {Geometric and Functional Analysis},
  volume  = {24},
  number  = {1},
  pages   = {269--296},
  year    = {2014},
  doi     = {10.1007/s00039-014-0258-7}
}

@misc{Fraczyk,
  author       = {Fr{a}czyk, Miko{\l}aj},
  title        = {Infinitesimal containment and sparse
                  factors of {iid}},
  howpublished = {arXiv:2512.09301},
  year         = {2025}
}

@article{HLW2006,
  author  = {Hoory, Shlomo and Linial, Nathan and Wigderson, Avi},
  title   = {Expander graphs and their applications},
  journal = {Bulletin of the American Mathematical Society},
  year    = {2006},
  volume  = {43},
  number  = {4},
  pages   = {439--561},
  doi     = {10.1090/S0273-0979-06-01126-8}
}

@book{kechris25,
 author = {Kechris, Alexander S.},
 title = {The theory of countable {Borel} equivalence relations},
 fseries = {Cambridge Tracts in Mathematics},
 series = {Camb. Tracts Math.},
 issn = {0950-6284},
 volume = {234},
 isbn = {978-1-00-956229-4; 978-1-00-956225-6},
 year = {2025},
 publisher = {Cambridge: Cambridge University Press},
 language = {English},
 doi = {10.1017/9781009562256},
 zbMATH = {7921638},
 Zbl = {1565.03005}
}

@article{HKL,
 author = {Harrington, L. A. and Kechris, A. S. and Louveau, A.},
 title = {A {Glimm}-{Effros} dichotomy for {Borel} equivalence relations},
 fjournal = {Journal of the American Mathematical Society},
 journal = {J. Am. Math. Soc.},
 issn = {0894-0347},
 volume = {3},
 number = {4},
 pages = {903--928},
 year = {1990},
 language = {English},
 doi = {10.2307/1990906},
 zbMATH = {9532},
 Zbl = {0778.28011}
}

@misc{TCSExpanders,
 author = {Jun-Ting Hsieh and Alexander Lubotzky and Sidhanth Mohanty and Assaf Reiner and Rachel Yun Zhang},
 title = {Explicit {Lossless} {Vertex} {Expanders}},
 year = {2025},
 howpublished = {Preprint, {arXiv}:2504.15087 [math.{CO}] (2025)},
 url = {https://arxiv.org/abs/2504.15087},
 arXiv = {arXiv:2504.15087}
}

@article{NV,
  author  = {Naryshkin, Petr and Vaccaro, Andrea},
  title   = {Hyper-{$u$}-amenability and hyperfiniteness
             of treeable equivalence relations},
  journal = {Forum of Mathematics, Sigma},
  volume  = {14},
  year    = {2026},
  pages   = {e29, 1--18},
  doi     = {10.1017/fms.2026.10171}
}

\appendix

\section{Proof of Theorem~\ref{thm:EIBlackBox}}

The proof is done in two steps.
In the first step, we prove the unweighted version of Theorem~\ref{thm:EIBlackBox}, that is, the case when $u_v=1$ for every $v\in V_0$.
The general version is then deduced by integrating the unweighted one.

\subsection{Unweighted version}
Let $H_0=(V_0,E_0)$ be a graph without parallel edges and loops, and set $n=|V_0|$ and $m=|E_0|$.
The argument follows closely the one from \cite{BGH} with the only difference that we need to control also the colorings that are ``invisible'' in the limit.

Fix $k\in \mathbb{N}$.
A ($\{0,1\}$-){\bf\emph{coloring profile}} are sequences of integers $(A,B)$ such that $A=(a_v)_{v\in V_0}$ and $B=(b_{vw})_{vw\in E_0}$, where $0\le a_v\le k/2$ and $0\le b_{vw}\le \min\{a_v,a_w\}$.
We interpret $(A,B)$ as a constraint for a coloring of a $k$-lift of $H_0$, namely, $a_v$ is the number of $1$s assigned to elements $\pi^{-1}(v)$, and $b_{vw}$ is the number of edges in $\pi^{-1}(vw)$ with both endpoints labeled with $1$.
We assign to each coloring profile \((A,B)\) the vertex and edge distributions
$$\mu_{A,v}=\frac{1}{k}
\begin{pmatrix}
    k-a_v & a_v
\end{pmatrix}
$$
and
$$
\mu_{A,B,vw}=\frac{1}{k}
\begin{pmatrix}
k-a_v-a_w+b_{vw} & a_w-b_{vw}\\
a_v-b_{vw} & b_{vw}
\end{pmatrix}
$$
for every $v\in V_0$ and $vw\in E_0$, respectively, where the rows and columns are indexed by $\{0,1\}$, with the rows corresponding to $v$ and the columns to $w$.
We also define $M=\max_{v\in V_0} a_v$.

\begin{proposition}\label{pr:VertexBound}
    Let $(A,B)$ be a coloring profile.
    The number of $X\subseteq V_0\times [k]$ such that $a_v=|X_v|$ for every $v\in V_0$, where $X_v=\{i\in [k]:(v,i)\in X\}$, is at most
    $$\exp\left(k\sum_{v\in V_0}\mathcal{H}\left(\mu_{A,v}\right)\right).$$
\end{proposition}
\begin{proof}
    The number of such sets $X$ is given by the formula
    $$\prod_{v\in V_0}\binom{k}{a_v}.$$
    We upper bound each factor separately.

    Let $v\in V_0$.
    Then we have
    \begin{equation}\label{eq:EqualityBinom}
        1\ge \binom{k}{a_v}\left(\frac{a_v}{k}\right)^{a_v}\left(1-\frac{a_v}{k}\right)^{k-a_v}=\binom{k}{a_v}\exp\left(-kh\left(\frac{a_v}{k}\right)\right),
    \end{equation}
    where the inequality is from the binomial formula and the equality from the definition of entropy $h\left(\frac{a_v}{k}\right)$.
    The claim follows from the fact that $\mathcal{H}(\mu_{A,v})=h\left(\frac{a_v}{k}\right)$.
\end{proof}

\begin{proposition}\label{pr:EdgeBound}
    Let $(A,B)$ be a coloring profile, and $X\subseteq V_0\times [k]$ be such that $a_v=|X_v|$ for every $v\in V_0$, where $X_v=\{i\in [k]:(v,i)\in X\}$.
    Then the number of $k$-lifts of $H_0$ that satisfy
    $$b_{vw}=|\{xy\in \pi^{-1}(vw):x\in X_v \ \text{ and } \ y\in X_w\}|$$
    for every $vw\in E_0$ is at most
    $$(k!)^m\cdot (4M+2)^m\exp\left(-k\sum_{vw\in E_0}\mathcal{I}(\mu_{A,B,vw})\right).$$
\end{proposition}
\begin{proof}
    Let $vw\in E_0$.
    Then there are exactly
    $$\binom{a_v}{b_{vw}}\binom{a_w}{b_{vw}}b_{vw}!\binom{k-a_w}{a_v-b_{vw}}(a_v-b_{vw})!(k-a_v)!=k!\frac{\binom{a_w}{b_{vw}}\binom{k-a_w}{a_v-b_{vw}}}{\binom{k}{a_v}}$$
    perfect matchings that satisfy the constraint about $b_{vw}$ for $X_v$ and $X_w$.
    As in the proof of Proposition~\ref{pr:VertexBound}, we have
    $$\binom{a_w}{b_{vw}}\binom{k-a_w}{a_v-b_{vw}}\le \exp\left(a_wh\left(\frac{b_{vw}}{a_w}\right)+(k-a_w)h\left(\frac{a_v-b_{vw}}{k-a_w}\right)\right).$$
    Additionally, the exponent can be expressed using conditional entropy exactly
    $$a_wh\left(\frac{b_{vw}}{a_w}\right)+(k-a_w)h\left(\frac{a_v-b_{vw}}{k-a_w}\right)=k\left(\mathcal{H}(\mu_{A,B,vw})-\mathcal{H}(\mu_{A,w})\right).$$
    It remains to lower bound $\binom{k}{a_v}$.

    Consider the binomial random variable $\mathbb{X}$ with parameters $k$ and $\frac{a_v}{k}$.
    It follows that ${\bf E}(\mathbb{X})=a_v$, hence, by Markov inequality, we have
    $${\bf P}(\mathbb{X}\le 2a_v)\ge 1/2.$$
    Additionally, it is well-known that
    $${\bf P}(\mathbb{X}=\ell)\le {\bf P}(\mathbb{X}=a_v)$$
    for every $0\le \ell\le k$.
    Consequently, using \eqref{eq:EqualityBinom} from the proof of Proposition~\ref{pr:VertexBound}, we conclude that
    $$(2a_v+1)\binom{k}{a_v}\exp\left(-kh\left(\frac{a_v}{k}\right)\right)=(2a_v+1){\bf P}(\mathbb{X}=a_v)\ge \frac{1}{2},$$
    which, altogether, gives the estimate
    $$k!\frac{\binom{a_w}{b_{vw}}\binom{k-a_w}{a_v-b_{vw}}}{\binom{k}{a_v}}\le k!(4M+2)\exp\left(-k\mathcal{I}(\mu_{A,B,vw})\right).$$
    Multiplying these estimates along edges gives the claim.
\end{proof}

Let $H_1=(V_1,E_1)$ be a random $k$-lift of $H_0$, and $(A,B)$ be a coloring profile.
We say that $c:V_1\to \{0,1\}$ {\bf \emph{realizes $(A,B)$}} if $\mu_{c,v}=\mu_{A,v}$ and $\mu_{c,vw}=\mu_{A,B,vw}$ for every $v\in V_0$ and every $vw\in E_0$.
Combining Propositions~\ref{pr:VertexBound} and \ref{pr:EdgeBound}, the union bound gives that the probability that a random $k$-lift of $H_0$ admits a coloring that realizes the coloring profile $(A,B)$ is at most
$$(4M+2)^m\exp\left(-k\left(\sum_{vw\in E_0}\mathcal{I}(\mu_{A,B,vw})-\sum_{v\in V_0}\mathcal{H}(\mu_{A,v})\right)\right).$$

Fix $M\in \mathbb{N}$.
There are at most $(M+1)^{n+m}$ many coloring profiles $(A,B)$ with $M=\max_{v\in V_0} a_v$.
Suppose that such a coloring profile $(A,B)$ fails the conclusion of Theorem~\ref{thm:EIBlackBox} (with weights $u_v=1$ for every $v\in V_0$).
Then, as there is $v_0\in V_0$ such that $a_{v_0}=M$, we have
\begin{equation*}
    \begin{split}
        \exp\left(-k\left(\sum_{vw\in E_0}\mathcal{I}(\mu_{A,B,vw})-\sum_{v\in V_0}\mathcal{H}(\mu_{A,v})\right)\right)\le & \ \exp\left(-k(\lambda-1)\sum_{v\in V_0}\mathcal{H}(\mu_{A,v})\right)\\
        \le & \ \exp\left(-k(\lambda-1)h\left(\frac{a_{v_0}}{k}\right)\right)\\
        \le & \ \exp\left((\lambda-1)M\log\left(\frac{M}{k}\right)\right)\\
        \le  & \ \left(\frac{M}{k}\right)^{(\lambda-1)M}
    \end{split}
\end{equation*}
Consequently, the union bound gives that the probability that a random $k$-lift of $H_0$ admits a coloring that violates the conclusion of Theorem~\ref{thm:EIBlackBox} (with weights $u_v=1$ for every $v\in V_0$) is at most
$$\sum_{M=1}^{\lfloor k/2\rfloor} (M+1)^{n+m}(4M+2)^m \left(\frac{M}{k}\right)^{(\lambda-1)M}.$$
Note that when $M=0$, the corresponding coloring is constant $0$ and satisfies \eqref{eq:BlackBoxEntropyIneq}.
This can be further bounded as
\begin{equation*}
    \begin{split}
\le & \ \frac{1}{k^{(\lambda-1)}}\sum_{M=1}^{\lfloor k/2\rfloor} (M+1)^{n+m}(4M+2)^m M^{(\lambda-1)}\left(\frac{1}{2}\right)^{(\lambda-1)(M-1)}\\
        \le & \ \frac{1}{k^{(\lambda-1)}}\sum_{M=1}^{\infty} (M+1)^{n+m}(4M+2)^m M^{(\lambda-1)}\left(\frac{1}{2}\right)^{(\lambda-1)(M-1)}\\
        \le & \ D_{H_0,\lambda}\frac{1}{k^{(\lambda-1)}},
    \end{split}
\end{equation*}
where $D_{H_0,\lambda}$ is a constant.

Now we are ready to finish the first part of the proof.
Note that if $c:V_1\to \{0,1\}$ fails the unweighted version of \eqref{eq:BlackBoxEntropyIneq}, then so does any coloring $\hat{c}:V_1\to \{0,1\}$ that is created from $c$ by swapping the $0$ and $1$ on any fiber.
In particular, it suffices to consider colorings that realize some coloring profile.
By the argument above, asymptotically almost surely all such colorings satisfy the unweighted version of \eqref{eq:BlackBoxEntropyIneq}.

\subsection{Weighted version}
Suppose that $H_1$ is a $k$-lift of $H_0$ that satisfies the conclusion of Theorem~\ref{thm:EIBlackBox} for every $\{0,1\}$-coloring of $V_1$ with weights $u_v=1$ for every $v\in V_0$.

Let $c:V_1\to \{0,1\}$ and $u_v\ge 0$ for every $v\in V_0$.
For every $t\ge 0$, define $c_t(x)=c(x)$ if $u_{\pi(x)}>t$ and $0$ otherwise.
We have that
\begin{equation}\label{eq:Last}
    \sum_{vw\in E_0} \mathcal{I}(\mu_{c_t,vw})\le \lambda\sum_{v\in V_0}\mathcal{H}(\mu_{c_t,v})
\end{equation}
holds for every $t\ge 0$.
Now we view both sides of \eqref{eq:Last} as functions of $t\ge 0$ and integrate
$$\sum_{vw\in E_0} \int_{0}^\infty\mathcal{I}(\mu_{c_t,vw}) \ dt\le \lambda\sum_{v\in V_0}\int_{0}^\infty\mathcal{H}(\mu_{c_t,v}) \ dt=\lambda\sum_{v\in V_0}\int_{0}^{u_v}\mathcal{H}(\mu_{c,v}) \ dt=\lambda\sum_{v\in V_0} u_v\mathcal{H}(\mu_{c,v}).$$
Finally, we have
$$\sum_{vw\in E_0} \int_{0}^\infty\mathcal{I}(\mu_{c_t,vw}) \ dt\ge \sum_{vw\in E_0} \int_{0}^{\min\{u_v,u_w\}}\mathcal{I}(\mu_{c_t,vw}) \ dt=\sum_{vw\in E_0} \min\{u_v,u_w\}\mathcal{I}(\mu_{c,vw}),$$
which finishes the proof.

\end{document}